\documentclass[12pt,a4paper,reqno]{amsart}

\usepackage{fullpage}
\usepackage{comment}
\usepackage{physics}
\usepackage{todonotes}
\usepackage{amsthm,amsmath,amsfonts,amssymb,mathtools}
\usepackage{dsfont,mathrsfs}
\usepackage{enumitem}
\usepackage[normalem]{ulem}
\usepackage[colorlinks,citecolor=blue,urlcolor=blue,linkcolor=blue]{hyperref}
\usepackage{graphicx}
\usepackage{tikz}
\usetikzlibrary{arrows.meta}
\definecolor{lightblue}{RGB}{91,173,210}

\newtheorem{theorem}{Theorem}[section]

\newtheorem{proposition}[theorem]{Proposition}

\newtheorem{lemma}[theorem]{Lemma}
\newtheorem{corollary}[theorem]{Corollary}

\newcommand{\FRK}[1]{\textcolor{olive}{\textsf{#1}}}

\theoremstyle{remark}
\newtheorem{remark}{Remark}
\newtheorem*{remark*}{Remark}

\newcommand{\LB}{\xleftrightarrow{\mathcal{L}}}
\newcommand{\noLB}{\mathrel{\ooalign{\hfil$\LB$\hfil\cr\hfil$/$\hfil\cr}}}
\newcommand{\inn}{\partial_{\mathrm{in}}}
\newcommand{\outb}{\partial_{\mathrm{ex}}}
\newcommand{\hhv}{\vec h}
\newcommand{\ind}[1]{\mathds{1}_{#1}}
\DeclareMathOperator{\supp}{supp}
\allowdisplaybreaks[2]

\title[An upper gap]{An upper gap for the near-critical planar Ising model}
\author{Jianping Jiang}
\address{Jianping Jiang \\ Yau Mathematical Sciences Center, Tsinghua University, Beijing 100084, China.}
\email{jianpingjiang@tsinghua.edu.cn}

\author{Frederik Ravn Klausen}
\address{Frederik Ravn Klausen \\ University of Cambridge, United Kingdom and University of Copenhagen, Denmark.}
\email{frk23@cam.ac.uk, klausen@math.ku.dk}
\begin{document}

%	\vspace{-3em}
	\begin{abstract}
		Let $\Phi^h$, with $h>0$, be the near-critical scaling limit of the planar Ising magnetization field, and let $\rho_h$ be the mass spectral measure in the K\"all\'en-Lehmann representation of the covariance of  $\Phi^h$. It has been proved that $\rho_h$ has a mass gap, i.e., $m_1(h):=\inf\supp(\rho_h)>0$. In this paper, we prove that every point in the support of $\rho_h$ strictly below $2m_1(h)$ is an isolated atom. In particular, $\rho_h$ has an atom with positive weight at $m_1(h)$ and an upper gap above $m_1(h)$. %More precisely, $\rho_h(\{m_1(h)\})>0$ and $\rho_h((m_1(h),m_1(h)+\epsilon))=0$ for some $\epsilon>0$.
	\end{abstract}
	
	\maketitle

	\section{Introduction and main result}
	Consider the Ising model on $a\mathbb Z^2$ with $a>0$ at the inverse critical temperature $\beta_c$ and external field $a^{15/8}h>0$. Let $\Phi^{a,h}$ be the rescaled magnetization field
	\[
	\Phi^{a,h}:=a^{15/8}\sum_{x\in a\mathbb Z^2}\sigma_x\delta_x,
	\]
	where $\delta_x$ is the unit Dirac point measure at $x$. Camia, Garban and Newman~\cite{CGN15,CGN16} proved that
	\[
	\Phi^{a,h} \text{ converges in distribution to }\Phi^h
	\qquad\text{as }a\downarrow0,
	\]
	where $\Phi^h$ with $h>0$ is a generalized random field on $\mathbb R^2$. %See [CJN21] for a review.

	Euclidean fields such as $\Phi^h$ on Euclidean space $(x,t)\in\mathbb R^2$ are related to quantum fields on relativistic space-time, essentially by analytically continuing from real $x\in\mathbb R$ to the imaginary axis.
	See~\cite{OS73,OS75,GJ87} for the details. It was predicted in~\cite{Zam89a,Zam89b} that the relativistic quantum field theory associated to $\Phi^h$ with $h>0$ has eight distinct types of particles whose masses are related to the Lie algebra $E_8$. This prediction has been supported experimentally \cite{CTW10} and numerically \cite{CH00}.
 	
	Let $H_h(x,t)$ be the covariance function of $\Phi^h$. Since $\Phi^h$ satisfies the Osterwalder--Schrader axioms~\cite{OS73,OS75}, the K\"all\'en--Lehmann spectral formula~\cite[Theorem 6.2.4]{GJ87} gives
	\begin{equation}\label{eq:KL}
		H_h(x,t)=\int_0^\infty\left(\int_{-\infty}^\infty
		e^{ipt}e^{-\sqrt{m^2+p^2}|x|}\frac{1}{2\sqrt{m^2+p^2}}\,dp\right)
		\frac m\pi\,\rho_h(dm)
	\end{equation}
	for $(x,t)\neq (0,0)$, where $\rho_h$ is a mass spectral measure of the relativistic quantum field theory obtained from $\Phi^h$; we follow the normalization in~\cite{CJN20c}. Let $m_1(h)$ be the (first) mass gap of $\rho_h$,
	\begin{equation}\label{eq:firstmass}
	m_1(h):=\inf\supp(\rho_h).
	\end{equation}
	It was proved in \cite{CJN20a} that $m_1(h)>0$ for $h>0$. See also~\cite{KR22, JK26} for different proofs.
	
	\begin{theorem}\label{th:main}
		For each $h>0$, $\supp(\rho_h) \cap [m_1(h),2m_1(h)-\Delta]$ contains finitely many points for all $\Delta>0$. In particular, there exists $\epsilon_h>0$ such that
		\[
		\rho_h(\{m_1(h)\})>0,\qquad
		\rho_h((m_1(h),m_1(h)+\epsilon_h))=0.
		\]
	\end{theorem}

	A corollary of Theorem~\ref{th:main} is the Ornstein--Zernike behavior of the covariance function $H_h$. Since $H_h$ is rotation invariant, we may define
	\[
	\widehat H_h(\sqrt{x^2+t^2}):=H_h(x,t),\qquad \forall (0,0)\neq (x,t)\in\mathbb R^2.
	\]
	\begin{corollary}
		We have
		\[
		\lim_{t\to\infty}\frac{\widehat H_h(t)}{t^{-1/2}e^{-m_1(h)t}}
		=\sqrt{\frac{m_1(h)}{2\pi}}\,\rho_h(\{m_1(h)\}).
		\]
	\end{corollary}
	This corollary is~\cite[Proposition A]{CJN20c}, which was proved under
	exactly the assumption of an upper gap.
	
	The stationary Gaussian process constructed in~\cite{CJN20c, CJN25} has covariance
	\[
	K_h(x):=\int_{-\infty}^\infty H_h(x,t)\,dt,\qquad \forall x\in\mathbb R.
	\]
	\begin{corollary}\label{cor:cov}
		There exists a constant $c_h\in(0,\infty)$ such that
		\[
		\left|e^{m_1(h)t}K_h(t)-\rho_h(\{m_1(h)\})\right|
		\le e^{-c_ht}
		\qquad\text{for all sufficiently large }t.
		\]
	\end{corollary}
	
	For the Ising model with zero external field, Bricmont and Fr\"ohlich~\cite{BF85a,BF85b} established the existence of an upper gap above the lowest mass at sufficiently high temperature in all dimensions $d\geq 2$. At sufficiently low temperature, they proved an analogous result for all $d\geq3$. For the weakly coupled $P(\phi)_2$ quantum field model, Glimm, Jaffe and Spencer~\cite{GJS74} proved that the physical mass $m>0$ is an isolated eigenvalue of the mass operator. 
	
	We first prove Theorem~\ref{th:main} at $h=1$. On $a \mathbb Z^2$, we take $a=2^{-N}$ and external field $H=a^{15/8}$. We abbreviate $m_1=m_1(1)$ and $\rho=\rho_1$. Letters $C, C_j, c, c_j$ denote positive constants that may change from place to place but are independent of $a$.
	
	\textbf{Proof strategy and organization}. 
   The overall strategy follows \cite{OAI26}, which established an upper gap above the lowest mass for the planar $O(3)$ spin field.
    In Section~\ref{sec:CMR}, we use the CMR representation~\cite{CMR98} to encode both spin covariance and boundary influence via light-blue connections. We prove a near-critical RSW-type estimate for light-blue connections in Lemma~\ref{lem:circuit}, and also bound a box-connection probability by a sum of covariances in Proposition~\ref{prop:boxconnection}. These enable us to prove ratio-mixing results for the near-critical Ising measure and also control the covariance between two row observables  on an infinite cylinder in Section~\ref{sec:fullcylinder}.
    %In Section~\ref{sec:torus}, we use a finite-volume magnetization comparison to bound the difference of free energies defined on dyadic squares.
    In Section~\ref{sec:fullcylinder}, we bound cylinder traces and compare cylinder observables with full-plane observables. These light-blue connection estimates are then used to prove that every non-vacuum cylinder state has energy at least $m_1$ in the iterated limits of the mesh and circumference of the cylinder (denoted by $w$). In Section~\ref{sec:lowenergystates}, we prove that, for each fixed $y<2m_1$, the number of cylinder states with energy below $y$ grows at most linearly in $w$ in the mesh limit by comparing the states in circumferences $2w$ and $w$. In Section~\ref{sec:continuum}, we construct a discrete spectral measure which detects both energies and momenta, and prove that it converges to a pushforward of a weighted $\rho$. Suitably chosen test functions show that every continuum mass in an interval near $m_1$ provides a cylinder state at each of order $w$ momenta. This implies that the interval contains only finitely many distinct masses and thus the main result of the paper.
	
	Even though the main approach is motivated by \cite{OAI26}, the exact implementations are different. More precisely, we prove finite-volume estimates using ratio mixing of Ising measures and then use light-blue connections to relate the smallest positive cylinder energy to the bottom mass $m_1$, while \cite{OAI26} takes the finite-volume estimate from its companion paper~\cite{OAI26a} (proved by totally different methods) and uses reflection symmetry and weighted sign clusters to establish that relation. The counting argument in Section~\ref{sec:lowenergystates} follows~\cite{OAI26}.  The passage from the discrete spectral measure to its continuum limit in Section~\ref{sec:continuum} is also similar to that of~\cite{OAI26}. 
    %\FRK{We expect these arguments to work in quite large generality.} 

	\section{CMR representation and boundary comparison}\label{sec:CMR}
	We work in $\mathbb Z^2$ throughout this section. For finite $\Lambda\subset\mathbb Z^2$, the Ising model on $\Lambda$ at inverse temperature $\beta\ge0$, with external fields $\hhv=(h_u)_{u\in\Lambda}$ and boundary condition $\eta\in\{-1,+1\}^{\mathbb Z^2}$, is the probability measure
	\[
	\mu^\eta_{\Lambda,\beta,\hhv}(\sigma)
	=\frac{1}{Z^\eta_{\Lambda,\beta,\hhv}}
	\exp\left[
	\beta\sum_{\substack{u,v\in\Lambda\\u\sim v}}\sigma_u\sigma_v
	+\beta\sum_{\substack{u\in\Lambda,\,v\notin\Lambda\\u\sim v}}\sigma_u\eta_v
	+\sum_{u\in\Lambda}h_u\sigma_u\right],
	\qquad \sigma\in\{-1,+1\}^\Lambda,
	\]
	where $u\sim v$ means that $u$ and $v$ are nearest neighbors (each unoriented edge is counted once) and $Z^\eta_{\Lambda,\beta,\hhv}$ is the partition function. We write $\eta=f$ for the free boundary condition (i.e., $\eta_v=0$ for each $v$) and $\eta=+$ (resp.\ $-$) for all plus (resp.\ minus) boundary conditions. Let $\langle\,\cdot\,\rangle^\eta_{\Lambda,\beta,\hhv}$ be the expectation
	with respect to $\mu^\eta_{\Lambda,\beta,\hhv}$. Write 
	\[\langle\sigma_u;\sigma_v\rangle^\eta_{\Lambda,\beta,\hhv}:=\langle\sigma_u\sigma_v\rangle^\eta_{\Lambda,\beta,\hhv}-\langle\sigma_u\rangle^\eta_{\Lambda,\beta,\hhv}\langle\sigma_v\rangle^\eta_{\Lambda,\beta,\hhv}.\]
	 Let $\overline{\Lambda}:=\Lambda \cup \outb \Lambda$ with
	\[
	\outb\Lambda:=\{u\in\Lambda^c:u\sim v\text{ for some }v\in\Lambda\},
	\quad
	\inn\Lambda:=\{u\in\Lambda:u\sim v\text{ for some }v\in\Lambda^c\}.
	\]
	
	We first introduce the CMR representation from~\cite{CMR98}. Let $\sigma\sim\mu^\eta_{\Lambda,\beta,\hhv}$ and
	$\sigma'\sim\mu^{\eta'}_{\Lambda,\beta,\hhv}$ be independent. Throughout, we assume that the boundary conditions are either both fixed or both free. For fixed boundary conditions, extend $\sigma$ and $\sigma'$ to $\outb \Lambda$ by $\eta$ and $\eta'$, respectively. For free boundary conditions, replace $\overline{\Lambda}$ by $\Lambda$ throughout the construction. Define $\tau_u:=\sigma_u\sigma'_u$. Conditional on $\tau$, the interaction along the edge $uv$ and the field term at $u$ in the two-replica weight are, respectively,
	\[
	\beta\sigma_u\sigma_v(1+\tau_u\tau_v),\qquad h_u\sigma_u(1+\tau_u).
	\]

	On the \emph{disagreement set}
	\[
	D:=\{u\in\overline{\Lambda}:\tau_u=-1\},
	\]
	the field at $u\in D$ and the interaction between $u\in D$ and $v\in \overline{\Lambda}\setminus D$ are both zero. So the spins $\sigma$ restricted to $D$ (more precisely, the induced graph of $D$) follow the zero-field Ising model at inverse temperature $2\beta$ with boundary conditions inherited from $\eta$ and $\eta'$. If we perform the Edwards--Sokal coupling~\cite{ES88} on this Ising
	model, the resulting FK open edges are the \emph{light-blue} edges from the CMR representation \cite{CMR98}. In other words, the light-blue graph $\mathcal L$ is Bernoulli bond percolation with parameter $1-e^{-4\beta}$ on
	\[
	\{uv:u\sim v,\ u,v\in\overline{\Lambda},\ \{u,v\} \cap \Lambda \neq \emptyset, \ \sigma_u=\sigma_v=-\sigma'_u=-\sigma'_v\}.
	\]
	Its vertex set is $D$. Agreement vertices are not vertices of $\mathcal L$. Conditional on the disagreement set and its light-blue bonds, every (light-blue) component containing no boundary vertex has an independent fair choice between $+-$ and $-+$. Write $u\LB v$ for the event that $u$ and $v$ are connected by a nearest-neighbor path of light-blue edges; write $A \LB B$ if there exist $u\in A$ and $v\in B$ such that $u \LB v$. Let $\mathbb P^{\eta,\eta'}_{\Lambda,\beta,\hhv}$ be the joint law of the two spin configurations and the light-blue bonds.
	
   The following lemma is a consequence of \cite[Theorem 2 and its remark]{CMR98}. For completeness, we give a proof.
	\begin{lemma}[\cite{CMR98}]\label{lem:cmr}
		For each finite $\Lambda \subset \mathbb Z^2$ and $u,v\in \Lambda$, we have
		\begin{align*}
			&\mathbb P^{\eta,\eta}_{\Lambda,\beta,\hhv}(u\LB v)
			=\tfrac12\langle\sigma_u;\sigma_v\rangle^\eta_{\Lambda,\beta,\hhv}, \qquad \forall \eta \in \{-1,+1\}^{\mathbb Z^2} \cup \{f\},\\
			&\mathbb P^{+,-}_{\Lambda,\beta,\hhv}(u\LB\outb\Lambda)
			=\tfrac12\left[\langle\sigma_u\rangle^+_{\Lambda,\beta,\hhv}
			-\langle\sigma_u\rangle^-_{\Lambda,\beta,\hhv}\right].
		\end{align*}

%		\leavevmode
%		\begin{enumerate}[label=(\alph*)]
%			\item
%			$\displaystyle
%			\mathbb P^{\eta,\eta}_{\Lambda,\beta,\hhv}(u\LB v)
%			=\tfrac12\langle\sigma_u;\sigma_v\rangle^\eta_{\Lambda,\beta,\hhv}$,
%			and
%			\[
%			\mathbb P^{+,-}_{\Lambda,\beta,\hhv}(u\LB\partial\Lambda)
%			=\tfrac12\left[\langle\sigma_u\rangle^+_{\Lambda,\beta,\hhv}
%			-\langle\sigma_u\rangle^-_{\Lambda,\beta,\hhv}\right].
%			\]
%			% Margin on part (b): Not used but might be useful.
%			\item For every $\Delta\subset\Lambda$,
%			\begin{align*}
%				&d_{\rm TV}\left(\mu^\eta_{\Lambda,\beta,\hhv}(\sigma_\Delta\in\cdot),
%				\mu^{\eta'}_{\Lambda,\beta,\hhv}(\sigma_\Delta\in\cdot)\right)\\
%				&\qquad\le\mathbb P^{\eta,\eta'}_{\Lambda,\beta,\hhv}
%				(\inn\Delta\LB\outb\Lambda)
%				\le 2\mathbb P^{+,-}_{\Lambda,\beta,\hhv}(\inn\Delta\LB\outb\Lambda),
%			\end{align*}
%			where $d_{\rm TV}$ is the total variation distance between the two
%			probability measures restricted to $\Delta$.
%		\end{enumerate}
	\end{lemma}
	\begin{proof}
		Note that
		\[
		(\mu^\eta_{\Lambda,\beta,\hhv}\otimes\mu^\eta_{\Lambda,\beta,\hhv})
		\left[(\sigma_u-\sigma'_u)(\sigma_v-\sigma'_v)\right]
		=2\langle\sigma_u;\sigma_v\rangle^\eta_{\Lambda,\beta,\hhv}.
		\]
		If $u,v$ are in the same light-blue component, the product is $4$. If they belong to different components, its conditional expectation is zero, and it is also zero when either $u$ or $v$ is an agreement vertex.
		For the second identity, the right-hand side is
		\[
		(\mu^+_{\Lambda,\beta,\hhv}\otimes\mu^-_{\Lambda,\beta,\hhv})
		\left[(\sigma_u-\sigma'_u)/2\right].
		\]
		If $u$ is an agreement vertex, then $\sigma_u-\sigma'_u=0$. The half-difference has conditional expectation zero on a component containing no vertex of $\outb\Lambda$, and equals one on a component intersecting $\outb\Lambda$.
%		For part (b), condition on the disagreement set $D$ and the light-blue
%		bonds on the subgraph induced by $D$. Every component meeting
%		$B_+:=\{u\in\outb\Lambda:(\eta_u,\eta'_u)=(+,-)\}$ is assigned $(+,-)$.
%		Every component meeting
%		$B_-:=\{u\in\outb\Lambda:(\eta_u,\eta'_u)=(-,+)\}$ is assigned $(-,+)$.
%		On each component missing $\outb\Lambda$, the assignment is either
%		$(+,-)$ or $(-,+)$ with equal probability. Replace it by either $(+,+)$
%		or $(-,-)$ with equal probability, while leaving every component touching
%		$\partial\Lambda$ unchanged. This preserves both spin marginals. The
%		coupled configurations now differ in $\Delta$ exactly when a component
%		touching $\outb\Lambda$ reaches $\Delta$. This proves the first inequality
%		in part (b). For the second inequality we have
%		\begin{align*}
%			&\mathbb P^{\eta,\eta'}_{\Lambda,\beta,\hhv}(\inn\Delta\LB\outb\Lambda)\\
%			&\quad=\mathbb P^{\eta,\eta'}_{\Lambda,\beta,\hhv}(\inn\Delta\LB B_+)
%			+\mathbb P^{\eta,\eta'}_{\Lambda,\beta,\hhv}(\inn\Delta\LB B_-)\\
%			&\quad\le\mathbb P^{+,-}_{\Lambda,\beta,\hhv}(\inn\Delta\LB\outb\Lambda)
%			+\mathbb P^{-,+}_{\Lambda,\beta,\hhv}(\inn\Delta\LB\outb\Lambda)
%			=2\mathbb P^{+,-}_{\Lambda,\beta,\hhv}(\inn\Delta\LB\outb\Lambda),
%		\end{align*}
%		where the inequality follows since a light-blue path touching $B_+$
%		persists if the first replica's spins increase and the second replica's
%		spins decrease, using the same Bernoulli bond variables. Thus
%		$\mathbb P^{\eta,\eta'}_{\Lambda,\beta,\hhv}(\inn\Delta\LB B_+)$ is
%		largest when $\eta=+$ and $\eta'=-$.
	\end{proof}

\begin{remark}
% The CMR representation is convenient because it turns our supercritical problem into a subcritical problem. This was done using duality in \cite{CIL10}, but in presence of an external field, duality is not available. 
The CMR representation is closely related to disagreement percolation. See~ \cite{AHP20,ding2023phase, lopez2026ising,van2026double} for various properties of disagreement percolation. In particular, the CMR representation was studied implicitly in \cite{lopez2026ising} and the FKG inequality was already proved in \cite[Proposition 3.1]{lopez2026ising}. %to the results presented in this section.   
 
\end{remark}

	Let $G=(V,E)$ be a finite graph and let $\Gamma_1,\Gamma_2\subset V$ with $\Gamma_1\cap\Gamma_2=\emptyset$. Take boundary conditions $\eta$ on $\Gamma_1$ and $\gamma$ on $\Gamma_2$. Write $Z^{\eta\gamma}_{G,\beta,\hhv}$ for the partition function of the Ising model on $G$ at inverse temperature $\beta$ and external fields $\hhv=(h_u)_{u\in V}$ with these boundary conditions. The light-blue bond construction can be applied to $G$ in the obvious way. %\FRK{The following switching trick was noted in \cite[Proposition 3.2]{AHP20}.}  
	\begin{lemma}\label{lem:ratio}
		Suppressing the common subscripts $G,\beta,\hhv$, for all $\eta,\eta' \in\{-1,+1\}^{\Gamma_1}$ and $\gamma, \gamma' \in\{-1,+1\}^{\Gamma_2}$,
		\[
		Z^{\eta\gamma}Z^{\eta'\gamma'}
		\mathbb P^{\eta\gamma,\eta'\gamma'}(\Gamma_1\noLB\Gamma_2)
		=Z^{\eta\gamma'}Z^{\eta'\gamma}
		\mathbb P^{\eta\gamma',\eta'\gamma}(\Gamma_1\noLB\Gamma_2).
		\]
	\end{lemma}
	\begin{proof}
		Conditional on $\Gamma_1\noLB\Gamma_2$, flip the assignment of every light-blue component touching $\Gamma_2$ (e.g., $(+,-)\mapsto(-,+)$). This exchanges $\gamma$ and $\gamma'$ while keeping $\eta$ and $\eta'$ unchanged, so it is a weight-preserving involution.
	\end{proof}
	
	Take two independent copies of $\mu^f_{\Lambda,\beta,\hhv}$ for some finite $\Lambda\subset\mathbb Z^2$ and $h_u\ge0$ for each $u$. Recall that $D$ is the set of disagreement vertices. By Lebowitz's lemma~\cite{Leb74}, the law of $D$ satisfies the FKG lattice condition. Writing $\nu=\mu^f_{\Lambda,\beta,\hhv}\otimes\mu^f_{\Lambda,\beta,\hhv}$,
	for all $\Lambda_1,\Lambda_2\subset\Lambda$, 
	\[
	\nu(D=\Lambda_1\cup\Lambda_2)\,\nu(D=\Lambda_1\cap\Lambda_2)
	\ge\nu(D=\Lambda_1)\,\nu(D=\Lambda_2).
	\]
	So $D$ is positively associated~\cite{FKG71} for the order given by inclusion. 
	\begin{lemma}\label{lem:LBFKG}
		For finite $\Lambda\subset\mathbb Z^2$, $\beta\ge0$, and $h_u\ge0$ for all $u\in\Lambda$, let $f,g$ be increasing functions of light-blue edges. Then
		\[
		\mathbb P^{f,f}_{\Lambda,\beta,\hhv}(fg)
		\ge\mathbb P^{f,f}_{\Lambda,\beta,\hhv}(f)\,
		\mathbb P^{f,f}_{\Lambda,\beta,\hhv}(g).
		\]
	\end{lemma}
    
	\begin{proof}
		Conditional on $D=\Delta\subset\Lambda$, the light-blue graph is FK percolation on the induced graph of $\Delta$, with edge parameter $1-e^{-4\beta}$. So the conditional law satisfies the FKG inequality. Let
		\[
		F(\Delta):=\mathbb P^{f,f}_{\Lambda,\beta,\hhv}(f\mid D=\Delta),
		\qquad G(\Delta):=\mathbb P^{f,f}_{\Lambda,\beta,\hhv}(g\mid D=\Delta).
		\]
		Then $F$ and $G$ are increasing in $\Delta$. The FKG inequalities for the conditional law and for $D$ give, suppressing the measure indices,
		\[
		\mathbb P(fg)=\mathbb E[\mathbb E(fg\mid D)]
		\ge\mathbb E[F(D)G(D)]
		\ge\mathbb E[F(D)]\,\mathbb E[G(D)]
		=\mathbb E(f)\,\mathbb E(g).\qedhere
		\]
	\end{proof}
	\begin{remark}
		At $\beta_c$ and uniform external field $H\ge0$, $\mu^f_{\Lambda,\beta_c,H}$ converges weakly to the unique infinite-volume measure. The corresponding light-blue laws converge locally, and thus the FKG inequality in the lemma passes to the limit.
	\end{remark}
	
	As an application, we prove the following boundary comparison result. For $k\in\mathbb N$, let $B_k:=[-k,k]^2\cap\mathbb Z^2$ and $B_k(u):=u+B_k$ for each $u\in\mathbb Z^2$.
	
	\begin{proposition}\label{prop:comparison}
		There exists $C\ge1$ such that, for all $\eta,\eta'\in\{-1,+1\}^{\mathbb Z^2}$, all $k\in\mathbb N$, and all $h_x\ge0$ for each $x\in B_{2k}$,
		\[
		\frac1C\le
		\frac{d\mu^\eta_{B_{2k},\beta_c,\hhv}}
		{d\mu^{\eta'}_{B_{2k},\beta_c,\hhv}}(\sigma_{B_k})
		\le C,\qquad \forall \sigma_{B_k}\in\{-1,+1\}^{B_k}.
		\]
	\end{proposition}
	\begin{proof}
		We may assume $k\ge3$, since otherwise changing the boundary condition changes the Hamiltonian by a uniformly bounded amount (independent of $\hhv$). Write $A:=B_{2k}\setminus B_k$, and let $E$ be the event that there is a $+$ circuit in $A$ surrounding $B_k$. By the FKG lattice property for the Ising measure, there exists $c>0$ independent of $k$ such that
		\[
		\mu^{\eta\tau}_{A,\beta_c,\hhv}(E)
		\ge\mu^{--}_{A,\beta_c,\vec0}(E)\ge c,
		\qquad \forall \tau\in\{-1,+1\}^{\inn B_k},
		\]
		where the last inequality follows from the RSW-type estimate for critical FK percolation and its dual~\cite[Corollary 5.1]{ DCHN11} as follows: The probability that there exist two dual open circuits in $B_{2k}\setminus B_k$ and a primal
		open circuit in between is at least a positive constant, and the Edwards--Sokal coupling~\cite{ES88} implies that this primal open circuit is $+$ with probability $1/2$.
        
        Therefore, writing
		$\mathcal{N}=\{\inn B_k\noLB\outb B_{2k}\}$, we have
		\begin{equation}\label{eq:probN}
			\mathbb P^{\eta\tau,\eta'\tau'}_{A,\beta_c,\hhv}(\mathcal{N})
			\ge\mu^{\eta\tau}_{A,\beta_c,\hhv}(E)
			\,\mu^{\eta'\tau'}_{A,\beta_c,\hhv}(E)
			\ge(c/2)^2,\qquad \forall \tau,\tau'\in\{-1,+1\}^{\inn B_k},
		\end{equation}
		where the first inequality holds because the $+$ circuit in replica one blocks every light-blue bridge of type $(-,+)$ and
		the $+$ circuit in replica two blocks every light-blue bridge of type $(+,-)$. The spatial Markov property gives, writing
		$\sigma=\sigma_{\inn B_k}$ in the boundary superscripts and
		$Z^{\eta\tau}=Z^{\eta\tau}_{A,\beta_c,\hhv}$,
		\begin{align}\label{eq:ratio}
			\frac{d\mu^\eta_{B_{2k},\beta_c,\hhv}}
			{d\mu^{\eta'}_{B_{2k},\beta_c,\hhv}}(\sigma_{B_k})
			=\frac{\mu^\eta_{B_{2k},\beta_c,\hhv}(\sigma_{\inn B_k})}
			{\mu^{\eta'}_{B_{2k},\beta_c,\hhv}(\sigma_{\inn B_k})}
			=\frac{Z^{\eta\sigma}}{Z^{\eta'\sigma}}\,
			\frac{\sum_{\tau\in\{-1,+1\}^{B_k}}w(\tau)Z^{\eta'\tau}}
			{\sum_{\tau\in\{-1,+1\}^{B_k}}w(\tau)Z^{\eta\tau}},
		\end{align}
		where
		\[
		w(\tau):=\exp\left[\beta_c\sum_{\substack{u,v\in B_k\\u\sim v}}
		\tau_u\tau_v+\sum_{u\in B_k}\tau_uh_u\right].
		\]
		Lemma~\ref{lem:ratio} and~\eqref{eq:probN} imply, for every $\tau\in\{-1,+1\}^{B_k}$,
		\begin{equation}\label{eq:probNbounds}
			(c/2)^2
			\le\mathbb P^{\eta\tau,\eta'\sigma}_{A,\beta_c,\hhv}(\mathcal{N})
			\le\frac{Z^{\eta\sigma}Z^{\eta'\tau}}{Z^{\eta'\sigma}Z^{\eta\tau}}
			\le\frac{1}{\mathbb P^{\eta\sigma,\eta'\tau}_{A,\beta_c,\hhv}(\mathcal{N})}
			\le(2/c)^2.
		\end{equation}
		This and~\eqref{eq:ratio} complete the proof of the proposition.
	\end{proof}
	
	\begin{remark}\label{rem:comparison}
		Proposition~\ref{prop:comparison} holds for other fixed ratios of radii with a different $C\ge1$. It extends to two replicas by multiplying their constants, and to the coupling measures with light-blue bonds. In particular,
		\[
		C^{-1} \mathbb P^{\tau,\tau'}_{B_{2k},\beta_c,\hhv}(F)\le
		\mathbb P^{\eta,\eta'}_{B_{2k},\beta_c,\hhv}(F)\le C\mathbb P^{\tau,\tau'}_{B_{2k},\beta_c,\hhv}(F)
		\]
		for $F$ depending only on the two spin configurations in $B_k$ and light-blue bonds in $B_k$, for all $k\in\mathbb N$.
	\end{remark}
	
	In the rest of the section, we fix $\beta=\beta_c$, drop it from all measures, and use the uniform external field $H$ on each vertex. 
    
    Let $\mathbb P_H$ be the joint law of the two spin configurations and the light-blue bonds obtained from two independent Ising measures on $\mathbb Z^2$ at inverse temperature $\beta_c$, uniform external field $H\in\mathbb R$ and free boundary condition.
	
	\begin{lemma}\label{lem:anncrossing}
		There exists $c>0$ such that
		\[
		\mathbb P_0(B_k\LB\inn B_{3k})\ge c,\qquad \forall k\in\mathbb N.
		\]
	\end{lemma}
	\begin{proof}
		Let $q_k:=\mathbb P_0(B_k\LB\inn B_{3k})$. By Remark~\ref{rem:comparison}, there exists
		$C>0$ such that
		\begin{equation}\label{eq:annuluscrossing}
			\mathbb P^{\eta,\eta'}_{B_{6k},0}(B_k\LB\inn B_{3k})
			\le Cq_k,\qquad \forall \eta, \eta'\in\{-1,+1\}^{\mathbb{Z}^2}, k\in\mathbb N.
		\end{equation}
		Lemma \ref{lem:cmr} and the one-arm probability estimate~\cite[Lemma 5.4]{DCHN11} give
		\begin{equation}\label{eq:onearmLB}
			\mathbb P^{+,-}_{B_N,0}(0\LB\inn B_N)\geq \mathbb P^{+,-}_{B_N,0}(0\LB\outb B_N)
			=\langle\sigma_0\rangle^+_{B_N,0}
			\ge c_1N^{-1/8},\qquad \forall N\in\mathbb N.
		\end{equation}
	
		Fix $R\in \mathbb N$. Partition $\mathbb Z^2$ into \emph{blocks} $Rz+\{0,\ldots,R-1\}^2$ with $z\in\mathbb Z^2$. A light-blue path from $0$ to $\inn B_N$ induces a nearest-neighbor walk of visited blocks. We use a Peierls-type argument on the coarse lattice to bound this probability. Loop-erase the walk and keep its first $m:=\lfloor N/(4R)\rfloor$ blocks. Call the bottom left corner $Rz$ the \emph{root} of each block. Each retained root lies in $B_{N/4}$, and each retained block contains a vertex of the original light-blue path. Starting from that vertex, the fine path reaches $\inn B_N$, at distance at least $3N/4\ge10R$ from the block root if we choose $N\ge40R$.
		
		For any fixed simple coarse path, some residue class of the block indices $z$ modulo 20 in both coordinates contains at least $m/400$ indices, and the corresponding boxes $B_{6R}(Rz)$ are pairwise disjoint. There are at most $4^m$ possible coarse paths starting at the origin. Therefore, by~\eqref{eq:annuluscrossing},
		\[
		\mathbb P^{+,-}_{B_N,0}(0\LB\inn B_N)\le4^m(Cq_R)^{m/400}.
		\]
		If $4(Cq_R)^{1/400}<1$ for some $R\in \mathbb N$, the resulting exponential decay as $N\to\infty$ contradicts the power-law lower bound in~\eqref{eq:onearmLB}. Therefore, $\inf_{k\ge1}q_k>0$.
	\end{proof}

 It follows that light-blue circuits exist at all scales in the absence of a magnetic field. See also \cite[Theorem 3.24]{ding2023phase} and \cite[Lemma 3.11]{lopez2026ising} for similar results.
	\begin{lemma}\label{lem:circuit0}
		There exists $c>0$ such that, for all $k\in\mathbb N$,
		\[
		\mathbb P_0(\exists\text{ a light-blue circuit in }B_{4k}\setminus B_k
		\text{ surrounding }B_k)\ge c.
		\]
	\end{lemma}
	\begin{proof}
		Lemma~\ref{lem:anncrossing} implies that
		\[
		\mathbb P_0(\exists\text{ a horizontal }\mathcal{L}\text{-crossing of }[-k,k]\times[-3k,3k])
		\ge c/4,\qquad k\in\mathbb N,
		\]
		since a right exit of the annulus gives a horizontal crossing of $[k,3k]\times[-3k,3k]$ and the four possible exit directions have the same probability. By Lemma~\ref{lem:LBFKG} and its remark, $\mathbb P_0$ satisfies the FKG inequality.
		Since $\mathbb P_0$ is also invariant under lattice symmetries, the general RSW theorem~\cite[Theorem 1]{KST23} gives
		\[
		\mathbb P_0(\exists\text{ a horizontal }\mathcal{L}\text{-crossing of }[-4k,4k]\times[-k,k])
		>c_1>0,\qquad k\in\mathbb N.
		\]
		This proves the lemma by gluing four such crossings and using the FKG inequality.
	\end{proof}
	
	We next generalize Lemma~\ref{lem:circuit0} to the measure with external field $H>0$. It shows that there are light-blue circuits up to the scale of the correlation length $H^{- \frac{8}{15}}$. %\FRK{Such a result was shown for the near-critical random-cluster model in \cite[Sec. 8.3]{DCM22}. }
	
	\begin{lemma}\label{lem:circuit}
		Fix $H\ge0$. Let $F$ be the event that there exists a light-blue circuit in $B_{4k}\setminus B_k$ surrounding $B_k$. There are constants $c,C\in(0,\infty)$ independent of $H$ and $k$ such that
		\[
		\mathbb P^{\eta,\eta'}_{B_{8k},H}(F)\ge c\exp[-CH^2 k^{15/4}],
		\qquad \forall \eta,\eta'\in\{-1,+1\}^{\mathbb Z^2},\quad k\in\mathbb N.
		\]
	\end{lemma}
	\begin{proof}
		Lemma~\ref{lem:circuit0} and Proposition~\ref{prop:comparison} imply that there exists $c_0>0$ such that
		\begin{equation}\label{eq:circuit0}
			\mathbb P^{\eta,\eta'}_{B_{8k},0}(F)\ge c_0,\qquad k\in\mathbb N.
		\end{equation}
		Let
		\[
		S:=\sum_{u\in B_{8k}}(\sigma_u+\sigma'_u),\qquad
		M(t):=\mathbb E^{\eta,\eta'}_{B_{8k},0}(e^{tS}).
		\]
		The DSS inequality~\cite[Corollary 1.3]{DSS23}, the GKS inequality~\cite{Gri67,KS68} and the critical two-point bound~\cite[Proposition 5.5]{DCHN11} give, for all $t\in\mathbb R$,
		\begin{align*}
			(\ln M)''(t)
			&=\langle S;S\rangle^{\eta,\eta'}_{B_{8k},t}
			\le \langle S;S\rangle^{f,f}_{B_{8k},0}
			\le \langle S;S\rangle^{f,f}_{\mathbb Z^2,0}\\
			&\le C\sum_{u,v\in B_{8k}}[1+|u-v|]^{-1/4}
			\le Ck^{15/4}.
		\end{align*}
		Therefore $M(H)M(-H)\le\exp[CH^2k^{15/4}]$.
		The Cauchy--Schwarz inequality gives
		\begin{align*}
			[\mathbb P^{\eta,\eta'}_{B_{8k},0}(F)]^2
			&\le \mathbb E^{\eta,\eta'}_{B_{8k},0}[\ind F e^{HS}]
			\mathbb E^{\eta,\eta'}_{B_{8k},0}[e^{-HS}]\\
			&=\mathbb P^{\eta,\eta'}_{B_{8k},H}(F)M(H)M(-H)
			\le \mathbb P^{\eta,\eta'}_{B_{8k},H}(F)\exp[CH^2 k^{15/4}].
		\end{align*}
		Combining this with~\eqref{eq:circuit0} completes the proof.
	\end{proof}

Next, we use the circuits that exist up to the correlation length to bound the box-to-box connection probabilities in terms of point-to-point connection probabilities with a sharp prefactor that allows us to pass to the scaling limit later.     %\FRK{This extends \cite[Proposition 3.15]{lopez2026ising} from the critical to the near-critical regime.  }

    \begin{proposition}\label{prop:boxconnection}
		There exist $H_*,r,C\in(0,\infty)$ such that the following holds for every
		$H\in(0,H_*]$ and $\ell:=\lfloor rH^{-8/15}\rfloor$.
		If $Q,Q'$ are translates of $B_\ell$ whose concentric $8\ell$ boxes are disjoint, then
		\[
		\mathbb P_H(Q\LB Q')\le C\ell^{-15/4}\sum_{u\in Q,\,v\in Q'}\mathbb P_H(u\LB v).
		\]
	\end{proposition}

	\begin{proof}
		We  choose $H_*$ such that
		$rH_*^{-8/15}\ge2$. 
		Write $E:=\{Q\LB Q'\}$. Let $F$ and $F'$ be the events that  a light-blue circuit surrounds $Q$ and $Q'$, respectively, within the corresponding annulus of radii $\ell$ and $4\ell$. The FKG inequality in Lemma~\ref{lem:LBFKG} and Lemma~\ref{lem:circuit} give
		\begin{equation}\label{eq:bothcircuits}
			\mathbb P_H(E\cap F\cap F')\ge c_0^2\mathbb P_H(E).
		\end{equation}
		Ordering circuits by inclusion of their interiors, one can select the outermost light-blue circuit in each annulus.
		
		On $F\cap F'$, explore the two outermost light-blue circuits $\Gamma,\Gamma'$ from outside and then reveal all spins outside their strict interiors, and the light-blue edges with both endpoints outside the strict interiors. Let $\mathcal F$ denote this information. Write $\Delta$ for the strict interior defined by $\Gamma$ and include $\Gamma$ as its boundary. The circuit $\Gamma$ has a constant replica spin pair, either $(+,-)$ or $(-,+)$. Without loss of generality, we may assume the pair
		on $\Gamma$ is $(+,-)$. Then Lemma~\ref{lem:cmr} gives
		\[
		\mathbb P_H(u\LB \Gamma\mid \mathcal F)=\tfrac12
		(\langle \sigma_u\rangle^+_{\Delta,H}-\langle \sigma_u\rangle^-_{\Delta,H}),\qquad \forall u\in Q.
		\]
		The same identity holds if the pair on $\Gamma$ is $(-,+)$. When $H=0$, the right-hand side is $\langle \sigma_u\rangle^+_{\Delta,0}$.
		Comparison between boundary conditions and the critical one-arm probability~\cite{DCHN11} give
		\[
		\langle \sigma_u\rangle^+_{\Delta,0}\ge \langle \sigma_0\rangle^+_{B_{5\ell},0}
		\ge c_1\ell^{-1/8},\qquad \forall u\in Q.
		\]
		Changing the field from $0$ to $H$ changes each of the two magnetizations by at most
		\[
		\int_0^H\sum_{v\in\Delta}\langle \sigma_u;\sigma_v\rangle^{\pm}_{\Delta,t}\,dt
		\le \int_0^H\sum_{v\in\Delta}\langle \sigma_u;\sigma_v\rangle^f_{\Delta,0}\,dt
		\le CH\ell^{7/4},
		\]
		where the first inequality follows from the DSS inequality~\cite{DSS23}. Choose $r$ small such that
		\[
		CH\ell^{15/8}\le CH(rH^{-8/15})^{15/8}=Cr^{15/8}<c_1/2.
		\]
		Thus $CH\ell^{7/4}\le(c_1/2)\ell^{-1/8}$. So we have
		\begin{equation}\label{eq:conditionalarm}
			\mathbb P_H(u\LB \Gamma\mid \mathcal F)\ge(c_1/2)\ell^{-1/8},\qquad u\in Q.
		\end{equation}
        Let $N_Q$ and $N_{Q'}$ count the vertices in $Q$ and $Q'$ connected to $\Gamma$ and $\Gamma'$, respectively.
		\[
		N_Q:=\sum_{u\in Q}\ind{\{u\LB \Gamma\}},\qquad
		N_{Q'}:=\sum_{v\in Q'}\ind{\{v\LB \Gamma'\}}.
		\]
		Then \eqref{eq:conditionalarm} gives
		\[
		\mathbb E_H[N_Q\mid \mathcal F]\ge c_2\ell^{15/8},\qquad
		\mathbb E_H[N_{Q'}\mid \mathcal F]\ge c_2\ell^{15/8}.
		\]
		Let $G$ be the event that both circuits surround $Q$ and $Q'$ within their concentric $4\ell$ boxes, and these two circuits are connected outside both strict interiors; see Figure~\ref{fig:G}. Then $G$ is $\mathcal F$-measurable, and $E\cap F\cap F'\subset G$.
		\begin{figure}[htbp]
			\centering
			\begin{tikzpicture}[
				x=4mm, y=4mm,
				circuit/.style={draw=lightblue, line width=1.2pt, line join=round},
				box/.style={draw=black, line width=0.7pt},
				outer box/.style={box, dashed}
				]
				\foreach \shiftx/\boxlabel/\circuitlabel/\centerlabel in {
					0/Q/\Gamma/x,
					18/{Q'}/{\Gamma'}/{x'}
				}{
					\begin{scope}[shift={(\shiftx,0)}]
						% The concentric boxes have radii ell and 4 ell.
						\draw[outer box] (-4,-4) rectangle (4,4);
						%\node[above] at (0,4) {$B_{4\ell}(\centerlabel)$};
						
						\draw[box] (-1,-1) rectangle (1,1);
						\node at (0,0) {$\boxlabel$};
						
						% The circuit surrounds the inner box and stays in the annulus.
						\draw[circuit]
						(3,0) -- (3,2) -- (2,2) -- (2,3)
						-- (-2,3) -- (-2,2) -- (-3,2)
						-- (-3,-2) -- (-2,-2) -- (-2,-3)
						-- (1,-3) -- (1,-2) -- (3,-2) -- cycle;
						\node at (0,2) {$\circuitlabel$};
					\end{scope}
				}
				
				% The path meets each circuit at its endpoint.
				\draw[circuit]
				(3,0) -- (6,0) -- (6,1) -- (9,1)
				-- (9,-1) -- (12,-1) -- (12,0) -- (15,0);
			\end{tikzpicture}
			\caption{The event $G$. %\FRK{consisting of light blue circuits in the $(\ell,4\ell)$ annuli around and a path connecting those circuits. $\Gamma$ and $\Gamma'$ denote the outermost such circuits.} 
            }
			\label{fig:G}
		\end{figure}
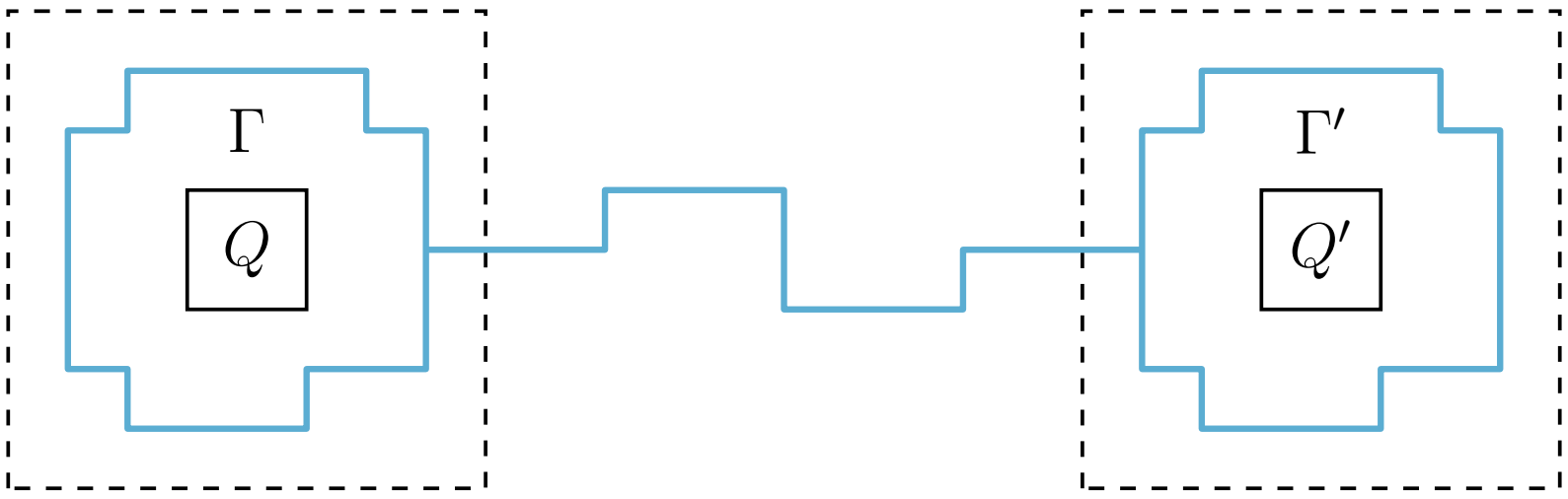
		
		Conditioned on $\mathcal F$, the two interiors are independent. So
		\begin{equation}\label{eq:NQQ'}
			\mathbb E_H[N_QN_{Q'}\mid \mathcal F]
			=\mathbb E_H[N_Q\mid \mathcal F]\mathbb E_H[N_{Q'}\mid \mathcal F]\ge c_2^2\ell^{15/4}.
		\end{equation}
		
		On $G$, each vertex counted in $N_Q$ connects to each vertex counted in $N_{Q'}$.
		Therefore, by \eqref{eq:NQQ'} and \eqref{eq:bothcircuits},
		\begin{equation*}
			\sum_{u\in Q,\,v\in Q'}\mathbb P_H(u\LB v) \ge \mathbb E_H[\ind G N_QN_{Q'}]\ge c_2^2\ell^{15/4}\mathbb P_H(G)
			\ge c_2^2c_0^2\ell^{15/4}\mathbb P_H(E).\qedhere
		\end{equation*}
	\end{proof}
	
%\FRK{With the proposition at hand the exponential decay result of \cite{CJN20a} can be improved to boxes of size the correlation length. Just as in the recent proof of near-critical OZ-asymptotics for the subcritical random-cluster model in \cite{DAM26} such a box-estimate is essential to obtain uniform bounds that pass to the scaling limit.}
	\begin{corollary}\label{cor:arm}
		There exist $C_1,C_2,c\in(0,\infty)$, with $C_2>r$, such that for each $H\in(0,H_*]$,
		\[
		\mathbb P^{\eta,\eta'}_{B_{2k},H}(B_\ell\LB \partial_{\rm in} B_k)
		\le C_1e^{-ckH^{8/15}},\qquad
		\forall k\ge C_2H^{-8/15},\quad \eta,\eta'\in\{-1,+1\}^{\mathbb Z^2}.
		\]
	\end{corollary}
	\begin{proof}
		Lemma~\ref{lem:cmr} implies (by restricting to paths in a fixed finite box first)
		\begin{equation}\label{eq:covbound}
			\mathbb P_H(u\LB v)\le\tfrac12 \langle \sigma_u;\sigma_v\rangle_{\mathbb Z^2,H}.
		\end{equation}
		For two boxes $Q,Q'$ of radius $\ell$ at distance comparable to $k\gg H^{-8/15}$
		but less than $2k$, Proposition~\ref{prop:boxconnection} and \cite[Theorem~1.1]{CJN20a} imply that
		\begin{align*}
			\mathbb P_{H}(Q\LB Q')
			&\le C\ell^{-15/4}\ell^4 k^{-1/4}e^{-ckH^{8/15}}
			=C(\ell/k)^{1/4}e^{-ckH^{8/15}}.
		\end{align*}
		Cover $\inn B_k$ by $O(k/\ell)$ such boxes. Since $\ell$ is comparable to
		$rH^{-8/15}$, we get
		\begin{equation*}
			\mathbb P_{H}(B_\ell\LB \partial_{\rm in} B_k)
			\le C_3\frac{k}{\ell}(\ell/k)^{1/4}e^{-ckH^{8/15}}
			\le C_4 e^{-c_1kH^{8/15}},\qquad \forall k\ge C_2H^{-8/15}. 
		\end{equation*}
		Proposition~\ref{prop:comparison} and Remark~\ref{rem:comparison} give
		\[\mathbb P^{\eta,\eta'}_{B_{2k},H}(B_\ell\LB \partial_{\rm in} B_k)= \mathbb P^{\eta,\eta'}_{B_{2k},H}(B_\ell\LB \partial_{\rm in} B_k \text{ within }B_k)\leq C_5 \mathbb P_H(B_\ell\LB \partial_{\rm in} B_k).\]
		The corollary follows from the last two displayed inequalities.
	\end{proof}
	
	We next improve Proposition~\ref{prop:comparison}, under the assumption of a uniform external field, from uniformly bounded density ratios to density ratios exponentially close to $1$.

	\begin{proposition}\label{prop:density}
		There exist $H_*,c,C\in(0,\infty)$, with $c,C$ independent of $H$ but possibly depending on $H_*$, such that for all $\eta,\eta'\in\{-1,+1\}^{\mathbb Z^2}$ and $k\in\mathbb N$,
		\[
		\left|\frac{d\mu^\eta_{B_{2k},H}}{d\mu^{\eta'}_{B_{2k},H}}(\sigma_{B_k})-1\right|
		\le Ce^{-ckH^{8/15}},\qquad  H\in(0,H_*]
		, \forall \sigma_{B_k}\in\{-1,+1\}^{B_k}.
		\]
	\end{proposition}
		\begin{remark}
		Proposition \ref{prop:density} remains valid for any fixed ratio of the outer to inner radii greater than one, with possibly different constants.
	\end{remark}
	\begin{proof}
		By~\eqref{eq:ratio} and \eqref{eq:probNbounds} in the proof of Proposition \ref{prop:comparison}, writing $A=B_{2k}\setminus B_k$, we have
		\begin{equation}\label{eq:densitysandwich}
				\min_{\tau} \mathbb P^{\eta\tau,\eta'\sigma}_{A,H}(\partial_{\rm in} B_k\noLB \partial_{\rm ex} B_{2k})
				\le \frac{d\mu^\eta_{B_{2k},H}}{d\mu^{\eta'}_{B_{2k},H}}(\sigma_{B_k})
				\le \max_{\tau}\frac{1}{\mathbb P^{\eta\sigma,\eta'\tau}_{A,H}(\partial_{\rm in} B_k\noLB \partial_{\rm ex} B_{2k})}.
		\end{equation}
		We first consider $kH^{8/15}\ge16C_2$, with $C_2$ as in Corollary~\ref{cor:arm}. Cover $\inn B_{\lfloor3k/2\rfloor}$ by $C_3k/\ell$ boxes of radius $\ell$, each with a buffer of radius $k/8$ lying inside $B_{2k}\setminus B_k$ whenever $k\ge k_0$ for some $k_0\in\mathbb N$. Each light-blue path from $\inn B_k$ to $\outb B_{2k}$ visits one of the radius-$\ell$ boxes and subsequently exits its concentric $k/8$ box. Corollary~\ref{cor:arm} implies that for every $H\in(0,H_*]$,
		\begin{align*}
			\mathbb P^{\eta\tau,\eta'\sigma}_{A,H}(\partial_{\rm in} B_k\LB \partial_{\rm ex} B_{2k})
			&\le \frac{C_3k}{\ell}C_1\exp[-c(k/16)H^{8/15}]\\
			&\le C_4\exp[-c_1kH^{8/15}],\qquad \forall \eta,\eta',\tau,\sigma,
		\end{align*}
		where the last inequality first holds for all $kH^{8/15}\ge16C_2$ and $k\ge k_0$, and then for all $k\in\mathbb N$ by increasing $C_4$, which may depend on $H_*$. This and \eqref{eq:densitysandwich} prove the case $H\in(0,H_*]$ when $kH^{8/15}$ is large enough that $C_4e^{-c_1kH^{8/15}}\le1/2$, using $(1-x)^{-1}\le1+2x$ for $0\le x\le1/2$. Indeed, the absolute difference of the density from $1$ is at most $2C_4e^{-c_1kH^{8/15}}$. If $C_4e^{-c_1kH^{8/15}}\ge1/2$, we may just use Proposition~\ref{prop:comparison} to conclude the result by increasing $C_4$.
	\end{proof}

	\section{The full cylinder gap is at least the true mass}\label{sec:fullcylinder}
	
	We work in $a\mathbb Z^2$ with lattice spacing $a=2^{-N}$ for some $N\in \mathbb N$, $\beta=\beta_c$, and external
	field $H=a^{15/8}$ throughout this section. %Write a point as $(x,t)$.
	On the infinite cylinder
	\[
	\mathbb L_{a,w}\times a\mathbb Z,\qquad \mathbb L_{a,w}:=a\mathbb Z/w\mathbb Z,
	\]
	the horizontal coordinate is periodic with circumference $w \in \mathbb N$ and $\frac{w}{a}$ sites per row. 
    Throughout, $s \in \{1,-1\}^{\mathbb{L}_{a,w}}$ denotes a row of spins. 
	Let $T_{a,w}$ be the symmetric transfer matrix
	\begin{equation}\label{eq:T_awdef}
		\begin{aligned}
			T_{a,w}(s,s')&:=\exp\left[V_{a,w}(s)/2+\beta_c\sum_{x\in\mathbb L_{a,w}}s_xs'_x
			+V_{a,w}(s')/2\right],\\
			V_{a,w}(s)&:=\beta_c\sum_{x\in\mathbb L_{a,w}}s_xs_{x+a}+H\sum_{x\in\mathbb L_{a,w}}s_x.
		\end{aligned}
	\end{equation}
    		Then $T_{a,w}$ is a $2^{\frac{w}{a}}\times2^{\frac{w}{a}}$ matrix and satisfies $T_{a,w}=DA^{\otimes \frac{w}{a}}D$,
		where $D$ is the diagonal matrix with $D(s,s)=\exp[V_{a,w}(s)/2]$ and
		\[
		A=\begin{pmatrix}e^{\beta_c}&e^{-\beta_c}\\ e^{-\beta_c}&e^{\beta_c}\end{pmatrix}.
		\]

		$A$ has two positive eigenvalues. Sylvester's law of inertia implies that $T_{a,w}$ and $A^{\otimes \frac{w}{a}}$ have the same number of positive eigenvalues, which is $2^\frac{w}{a}$. 
	The Perron--Frobenius theorem implies that the largest eigenvalue $\lambda_0(a,w)$
	is simple, i.e.,
	\[
	\lambda_0(a,w)>\lambda_1(a,w)\ge\lambda_2(a,w)\ge\cdots\ge
	\lambda_{2^{w/a}-1}(a,w)>0.
	\]
	Let $\Omega$ be the normalized positive Perron--Frobenius
	vector, which satisfies $T_{a,w} \Omega = \lambda_0(a,w)\Omega$ and  $\sum_s\Omega^2(s)=1$. Define
	\[
	\widehat T_{a,w}:=\frac{T_{a,w}}{\lambda_0(a,w)},\qquad
	\mathcal{H}_{a,w}:=-a^{-1}\ln \widehat T_{a,w},\qquad
	R_{a,w}(t):=\operatorname{Tr}e^{-t\mathcal{H}_{a,w}}.
	\]
	
	Then the corresponding energies of $\mathcal{H}_{a,w}$ are
	\[
	E_j(a,w):=a^{-1}\ln\frac{\lambda_0(a,w)}{\lambda_j(a,w)},
	\qquad j=0,1,2,\ldots,2^{w/a}-1.
	\]
	Note that $E_0(a,w)=0$, with corresponding
	eigenvector $\Omega$, and all other energies are positive. Write $e_a(w):=E_1(a,w)$
	for the smallest positive energy.
	
	The torus with vertical period $t\in \mathbb N$ has partition function
	\begin{equation}\label{eq:torusR}
		Z_a(w,t)=\operatorname{Tr}(T_{a,w}^{t/a})
		=\lambda_0^{t/a}(a,w)\operatorname{Tr}(\widehat T_{a,w}^{t/a})
		=\lambda_0^{t/a}(a,w)R_{a,w}(t).
	\end{equation}
	There is an equivalent probabilistic description. Define
	\begin{equation}\label{eq:markov}
		P_{a,w}(s,s'):=\frac{\Omega(s')}{\Omega(s)}\widehat T_{a,w}(s,s'),
		\qquad \pi_{a,w}(s):=\Omega^2(s).
	\end{equation}
	If $D_\Omega$ is the diagonal matrix with entries $\Omega(s)$, then
	$P_{a,w}=D_\Omega^{-1}\widehat T_{a,w}D_\Omega$. Moreover, $\widehat T_{a,w}\Omega=\Omega$ implies
	\begin{equation}\label{eq:detailedblance}
	\sum_{s'}P_{a,w}(s,s')=1,\qquad
	\pi(s)P_{a,w}(s,s')=\Omega(s)\widehat T_{a,w}(s,s')\Omega(s')=\pi(s')P_{a,w}(s',s).
	\end{equation}
	Thus $P_{a,w}$ is a reversible Markov chain with stationary law $\pi$. Let $\mu_{\mathrm{cyl},a,w}$ be the Ising measure defined on the infinite cylinder $\mathbb L_{a,w}\times a\mathbb Z$ at $\beta_c$ with uniform external field $a^{15/8}$, and let $\langle \cdot\rangle_{\mathrm{cyl},a,w}$ be its expectation. Then $\mu_{\mathrm{cyl},a,w}$ is also described by the stationary Markov chain defined in \eqref{eq:markov}, meaning that $\mu_{\mathrm{cyl},a,w}[\sigma_0 = s] = \pi_{a,w}(s)$. Here, $\sigma_{na}$ denotes the spin configuration on the row $\mathbb L_{a,w} \times \{na\}$. Moreover,
\begin{align}\label{eq:transfer_matrix_id}
        \mu_{\mathrm{cyl},a,w}[\sigma_0 = s, \sigma_{na} = s'] = \pi(s) P_{a,w}^n(s,s') = \Omega(s) \hat{T}^n(s,s') \Omega(s'). 
    \end{align}

	Let $\langle \cdot\rangle_{a\mathbb Z^2}$ (respectively, $\langle \cdot\rangle_{\mathbb T_{w,w},a}$)
	be the expectation of the Ising measure on $a\mathbb Z^2$ (respectively,
	$\mathbb L_{a,w}\times \mathbb L_{a,w}$) at $\beta_c$ and uniform external field $a^{15/8}$.

  The following lemma will be useful in Section \ref{sec:continuum}.
	\begin{lemma}\label{lem:comparison}
		Suppose the support of $F$ has a planar lift whose horizontal and vertical
		spans are both at most $3w/4$. Use this same lifted observable when changing
		the periods of the surrounding torus. There exist $C,c,N\in(0,\infty)$ such
		that, for all $w\ge N$ and $a^{15/8}\in(0,H_*]$,
		\begin{align*}
			|\langle F\rangle_{\mathbb T_{w,w},a}-\langle F\rangle_{\mathrm{cyl},a,w}|&\le C\|F\|_\infty e^{-cw},\\
			|\langle F\rangle_{a\mathbb Z^2}-\langle F\rangle_{\mathrm{cyl},a,w}|&\le C\|F\|_\infty e^{-cw},
		\end{align*}
		where $H_*$ is defined in Proposition~\ref{prop:density}.
	\end{lemma}
	\begin{proof}
		Enclose the support of $F$ in concentric squares of radii $0.4w$ and $0.45w$ so that the larger square embeds in $\mathbb L_{a,w}\times \mathbb L_{a,w}$, the cylinder $\mathbb L_{a,w}\times a\mathbb Z$, and $a\mathbb Z^2$. Conditioned on spins outside the larger square, the same interior specification applies in all three measures. Proposition~\ref{prop:density} with changed ratio $0.45/0.4$ bounds the total variation distance on the smaller square by $C\exp[-cw]$. Averaging the exterior spins and integrating $F$ completes the proof of the lemma.
	\end{proof}

The following lemma transfers the mixing statements into bounds on the kernel $ e^{-t \mathcal{H}_{a,w}}(s,s')$ above logarithmic scales. 

\begin{lemma}\label{lemma:semigroup_mixing}
There exist constants $c,C, c_0, c_1\in(0,\infty)$ such that, for all $a \in(0,H_*^{8/15}]$ and all sufficiently large $w$, we have, for every integer $t \in [c_0\ln(w), w/8]$,  % which can be thought of as logaritmic time mixing of the corresponding Markov chain, 
\begin{align}\label{eq:kernel_estimate}
    e^{-t \mathcal{H}_{a,w}}(s,s') \leq (1+Cw e^{-ct}) \Omega(s)\Omega(s'). 
\end{align}
Moreover, for every integer $n \geq c_0 \ln(w)$, 
\begin{align} \label{eq:Rexpdecay}
  0\leq \operatorname{Tr}(e^{-n \mathcal{H}_{a,w}}) - 1 \leq e^{-c_1n}. 
\end{align}
\end{lemma}
\begin{proof}
 Let $Z_t(s,s')$ be the partition function of the Ising model on the cylinder of height $t$,  $\text{cyl}(t) = a\mathbb{Z} \slash w \mathbb{Z} \times([0,t]\cap a\mathbb Z)$ (at $\beta_c$ with uniform external field $a^{15/8}$), with boundary condition $s$ on the bottom row $\mathtt{Row}_0 = \mathbb L_{a,w}\times\{0\}$ and $s'$ on the top row $\mathtt{Row}_t = \mathbb L_{a,w}\times\{t\}$.
		Lemma~\ref{lem:ratio} implies that
\begin{align*}
\frac{e^{-t\mathcal{H}_{a,w}}(s,s')e^{-t\mathcal{H}_{a,w}}(\eta,\eta')}{e^{-t\mathcal{H}_{a,w}}(s,\eta')e^{-t\mathcal{H}_{a,w}}(\eta,s')}    =\frac{Z_t(s,s')Z_t(\eta,\eta')}{Z_t(s,\eta')Z_t(\eta,s')} \leq \frac{1}{\mathbb P_{\text{cyl}(t)}^{ss',\eta\eta'}
(\mathtt{Row}_0 \noLB \mathtt{Row}_t)}.  
\end{align*}

		Cover the middle row of the slab by at most $Cw$ boxes of one fixed small physical radius $r:=\ell a$, with $\ell$ as in
		Corollary~\ref{cor:arm}. A light-blue path between $\mathtt{Row}_0$ and $\mathtt{Row}_t$ visits one of these boxes and then leaves a concentric square of radius $t/16$. The padded squares of radius $t/8$ lie in the slab and avoid both $\mathtt{Row}_0$ and $\mathtt{Row}_t$. Corollary~\ref{cor:arm} and a union bound imply that there are $t_0,c,C\in(0,\infty)$ such that
		\[
		\max_{\eta,\eta'}\mathbb P_{\text{cyl}(t)}^{ss',\eta\eta'}(\mathtt{Row}_0\LB\mathtt{Row}_t)
		\le Cw e^{-ct},\qquad \forall t_0 \leq t \leq w/8,\quad a \in(0,H_*^{\frac{8}{15}}].
		\]
Choose $c_0>2/c$. Then, for all large $w$ and all $t\in[c_0 \ln w,w/8]$, we have $Cwe^{-ct} \leq e^{-ct/2}\leq 1/2$.       
Therefore, using
		$1/(1-x)\le 1+2x$ for $x\in[0,1/2]$,  for all $a\in (0,H_*^{8/15}]$ and all large $w$, the following holds for integer $t \in [c_0\ln w, w/8]$:
\begin{align*}
e^{-t\mathcal{H}_{a,w}}(s,s')e^{-t\mathcal{H}_{a,w}}(\eta,\eta')  \leq (1+2Cw e^{-ct}) e^{-t\mathcal{H}_{a,w}}(s,\eta')e^{-t\mathcal{H}_{a,w}}(\eta,s').
\end{align*}

Multiplying by $\Omega(\eta)\Omega(\eta')$ and summing over $\eta, \eta'$ yields \eqref{eq:kernel_estimate} upon using that $\Omega$ is the normalized eigenvector of $\mathcal{H}_{a,w}$.

For the second part, using $\langle \Omega,\Omega \rangle:=\sum_s\Omega^2(s)=1$, we have $\operatorname{Tr}(  e^{-t \mathcal{H}_{a,w}}) \leq 1+Cw e^{-ct}$ for all integers $t\in [c_0\ln w, w/8]$. 
Set $m = \lceil c_0 \ln w \rceil$, and pick $c_0$ sufficiently large that $\operatorname{Tr}(  e^{-m\mathcal{H}_{a,w}}) -1  <  e^{-c'm}.$
Then for any integer $n \geq m$, 
\begin{align*}
    \operatorname{Tr}(e^{-n\mathcal{H}_{a,w}}) -1 = \sum_{j \geq 1} e^{-nE_j} 
    \leq (\sum_{j \geq 1} e^{-m E_j})^{{\frac{n}{m}}} \leq e^{-c_1n},
\end{align*}
where we used that, for $s \geq 1$ and $x_j \geq 0$, $\sum_j x_j^s \leq (\sum_j x_j)^s.$
\end{proof}

\begin{comment} We next prove that every non-vacuum cylinder state eventually has energy at least the bottom mass of the continuum covariance, \FRK{defined in \eqref{eq:firstmass}}. This improves the preliminary bound in Lemma~\ref{lem:gap}.

\todo[inline]{If I am not mistaken Lemma 4.1 not used in the proof of Proposition 4.4. There are limits so it is not a strict improvement. But it should be possible to use Prop 4.4. or some aspect of proof in the proof of Prop 5.1 below. Maybe we can omit Lemma 4.1. }
\todo[inline]{J: Proposition 4.4 does not imply Lemma 4.1 directly. Lemma 4.1 is used in the proof of Proposition 5.1.
}
\end{comment}

With the lemma at hand, we prove that the finite volume cylinder energy gaps $e_a(w)$ approximate the continuum exponential decay rate $m_1$.
    
	\begin{proposition}\label{prop:bottom}
		Along $w\in\mathbb N$, we have
		\[
		\liminf_{w\to\infty}\liminf_{a\downarrow0}e_a(w)\ge m_1.
		\]
	\end{proposition}
	\begin{proof}
Let 
 \[L^2(\pi):=\{\phi:\{-1,+1\}^{\mathbb L_{a,w}}\rightarrow \mathbb R: \sum_{s}\phi^2(s)\pi(s)<\infty\},\quad \langle \phi,\tilde{\phi}\rangle_{\pi}:=\sum_s \phi(s)\tilde{\phi}(s)\pi(s).\]
 Recall that $P_{a,w}=D_\Omega^{-1}\widehat T_{a,w}D_\Omega$. Thus $P_{a,w}$ and $\widehat T_{a,w}$ have the same eigenvalue $e^{-ae_a(w)}$. 

 Let $\psi$ be a real eigenvector of $P_{a,w}$ in $L^2(\pi)$ for this eigenvalue,
 i.e., $P_{a,w}\psi=e^{-ae_a(w)}\psi$, normalized by
	    \[
		\mathbb E_\pi\psi:=\sum_s\psi(s)\pi(s)=0,\qquad
		\mathbb E_\pi\psi^2=\sum_s\psi^2(s)\pi(s)=1.
		\]
Choose a fixed large $C_0$ and set $t_w:=\lceil C_0 \ln w\rceil$ such that $Cwe^{-ct_w}\leq 1$ for all large $w$ with $c$ and $C$ defined in \eqref{eq:kernel_estimate}.  By \eqref{eq:kernel_estimate}, we have

		\begin{equation}\label{eq:lone}
			\begin{aligned}
				e^{-e_a(w)t_w}
				&=\langle\psi,P_{a,w}^{t_w/a}\psi\rangle_\pi
				=\sum_{s,s'}\psi(s)P_{a,w}^{t_w/a}(s,s')\psi(s')\pi(s)\\
                &=\sum_{s,s'}\psi(s)e^{-t_w\mathcal{H}_{a,w}}(s,s')\psi(s')\Omega(s)\Omega(s')\\
				&\le 2\sum_{s,s'}|\psi(s)|\pi(s')|\psi(s')|\pi(s)
				=2[\mathbb E_\pi|\psi|]^2.
			\end{aligned}
		\end{equation}

Since $P_{a,w}$ is self-adjoint on $L^2(\pi)$ due to \eqref{eq:detailedblance}, we may choose a real orthonormal eigenbasis $\psi_0:=\mathbf 1,\ \psi_1:=\psi,\ \psi_2,\ldots$
		such that
		\[
		P_{a,w}\psi_j=e^{-aE_j}\psi_j,\quad E_0=0,\quad E_1=e_a(w),
		\quad E_j\ge e_a(w)\quad \forall j\ge1.
		\]

For $n \in \mathbb{N}\cup\{0\}$, let $F^{(n)}$ be $F$ evaluated at the spin configuration $\sigma_n$ on the row $\mathbb{L}_{a,w}\times \{n\}$.

Using \eqref{eq:transfer_matrix_id}, we see that,
   \begin{align*}
              \langle F^{(0)}F^{(n)} \rangle_{\text{cyl}} 
              & = \sum_{s,s'} \mu_{\text{cyl},a,w}[\sigma_0 = s, \sigma_{n} = s'] F(s) F(s') \\
              & = \sum_{s,s'} \pi(s) P_{a,w}^{n/a}(s,s') F(s) F(s') 
         = \langle F,P_{a,w}^{n/a} F \rangle_{\pi}.  
   \end{align*}

By stationarity, 
\begin{align*}
     \langle F^{(0)} \rangle_{\text{cyl}} = \sum_{s} \mu_{\text{cyl},a,w}[\sigma_0 = s] F(s) = \sum_{s} \pi(s) F(s) = \langle F, \psi_0 \rangle_{\pi}  =  \langle F^{(n)} \rangle_{\text{cyl}} 
\end{align*}
	
For a general function $F$ on $\{-1,+1\}^{\mathbb L_{a,w}}$, one may write
		\[
		F=\sum_{j\ge0}b_j\psi_j,\qquad b_j=\langle F,\psi_j\rangle_\pi.
		\]
		For $F_*:=\operatorname{sgn}\psi$,
		\begin{equation}\label{eq:b_1F_*}
			b_1=\langle F_*,\psi\rangle_\pi
			=\sum_s\operatorname{sgn}(\psi(s))\pi(s)\psi(s)=\mathbb E_\pi|\psi|.
		\end{equation}

Then
		\begin{equation}\label{eq:lower_bound_on_Cov}
			\begin{aligned}
				\operatorname{Cov}_{\mathrm{cyl},a,w}(F_*^{(0)},F_*^{(n)})
				&=\langle F_*,P_{a,w}^{n/a}F_*\rangle_\pi
				-\langle F_*,\psi_0\rangle_\pi^2\\
				&=\sum_{j\ge1}b_j^2 e^{-n E_j}
				\ge b_1^2 e^{-n E_1}\\
				&\ge \tfrac12 e^{-e_a(w)(n+t_w)}
			\end{aligned}
		\end{equation}
		for all large $w$ and $a^{15/8}\in(0,H_*]$, where we used \eqref{eq:b_1F_*} and	\eqref{eq:lone} in the last inequality.

  Next, we proceed to give an upper bound on any covariance in terms of connection probabilities in the CMR representation. 
     Let $F,G$ be real row functions with $|F(s)|,|G(s)|\le1$ for all $s\in\{-1,+1\}^{\mathbb L_{a,w}}$. We first consider a finite cylindrical slab containing the rows at heights $0$ and $d_w := \lceil \sqrt{w} \rceil$ with free boundary condition. Let $\mathtt{Row}_0:=\mathbb L_{a,w}\times\{0\}$ and $\mathtt{Row}_{d_w}:=\mathbb L_{a,w}\times\{d_w\}$. With two independent replicas, write $\tilde F,\tilde G$ for the corresponding functions on the second replica. Then
		\[
		\operatorname{Cov}_{\mathrm{slab}}(F^{(0)},G^{(d_w)})
		=\tfrac12\langle(F^{(0)}-\tilde F^{(0)})(G^{(d_w)}-\tilde G^{(d_w)})\rangle_{\mathrm{slab}}.
		\]
		Condition on the disagreement set, the agreement spins, and the light-blue configuration. On the event $\{\mathtt{Row}_0\noLB\mathtt{Row}_{d_w}\}$, reverse the orientations of all light-blue components meeting $\mathtt{Row}_0$ (i.e., $(+,-)\mapsto(-,+)$ and $(-,+)\mapsto(+,-)$). This switches the two configurations on $\mathtt{Row}_0$, leaves the two configurations on $\mathtt{Row}_{d_w}$ unchanged, and preserves the conditional law. Thus the expectation of $(F-\tilde F)(G-\tilde G)$ vanishes on that event. So we have proved
		\[
		|\operatorname{Cov}_{\mathrm{slab}}(F^{(0)},G^{(d_w)})|
		\le 2\mathbb P_{\mathrm{slab}}(\mathtt{Row}_0\LB\mathtt{Row}_{d_w}).
		\]
		At each fixed $a,w$, finite energy gives a positive conditional probability of a complete agreement row, uniformly in the spins on other rows. So all disagreement components are almost surely finite in the infinite cylinder. Therefore,
		\begin{equation}\label{eq:cyl-upper}
			|\operatorname{Cov}_{\mathrm{cyl},a,w}(F^{(0)},G^{(d_w)})|
			\le 2\mathbb P_{\mathrm{cyl},a,w}(\mathtt{Row}_0\LB\mathtt{Row}_{d_w}).
		\end{equation}
		
		Cover $\mathtt{Row}_0$ and $\mathtt{Row}_{d_w}$ by at most $Cw$ boxes of fixed small physical radius $r$. The event on the right-hand side of the last display is contained in the union of the connection events for at most
		$C^2w^2$ pairs of these boxes.
		
		Fix a pair $Q_i,Q_j$. Choose its horizontal separation in $[-w/2,w/2]$. We have $d_w\le w/2$ for all large $w$. Let $S$ and $S'$ be the squares of radii $5w/16$ and $7w/16$, centered at the midpoint of the centers of $Q_i$ and $Q_j$. Both $S$ and $S'$ embed in the cylinder. Both $Q_i$ and $Q_j$ have distance at least $w/16-O(r)$ from $\partial S$. A cylinder connection between $Q_i$ and $Q_j$ either has a path contained in $S$, or has a path from $Q_i$ to $\partial_{\mathrm{in}}S$; see Figure \ref{fig:Q_itoQ_j}. Proposition~\ref{prop:comparison} and its remark imply that
		\[
		\mathbb P_{\mathrm{cyl},a,w}(Q_i\LB Q_j\text{ within }S)
		\le C\mathbb P_{a\mathbb Z^2}(Q_i\LB Q_j).
		\]
		\begin{figure}[htbp]
			\centering
			\begin{tikzpicture}[
				x=4.25mm,y=4.25mm, font=\small, text=black,
				seam/.style={draw=black,dash pattern=on 2pt off 2.5pt,line width=.45pt},
				guide/.style={draw=black,densely dotted,line width=.45pt},
				dim/.style={draw=black,{Stealth[length=2.7pt]}-{Stealth[length=2.7pt]},line width=.45pt},
				fullpath/.style={draw=lightblue,line width=1.55pt,line join=round,line cap=round},
				remaining/.style={draw=lightblue,dash pattern=on 2.5pt off 1.8pt,
					line width=1.05pt,line join=round,line cap=round},
				localbox/.style={draw=black,fill=white,line width=.8pt}
				]
				% The edges x=-8 and x=8 in each panel are identified. The common
				% midpoint is the origin. The half-widths of S, S' are 5 and 7.
				\newcommand{\Frame}[1]{%
					\node[font=\sffamily\bfseries\small] at (0,9.32) {#1};
					\draw[seam] (-8,-7.2) -- (-8,7.75);
					\draw[seam] ( 8,-7.2) -- ( 8,7.75);
					\draw[dim] (-8,7.78) -- (8,7.78)
					node[midway,fill=white,inner xsep=3pt,inner ysep=1pt] {$w$};
					\draw[draw=black,fill=white,line width=.7pt] (-7,-7) rectangle (7,7);
					\draw[draw=black,fill=white,line width=.85pt] (-5,-5) rectangle (5,5);
					\node[anchor=north west,inner sep=2pt] at (-6.84,6.87) {$S'$};
					\node[anchor=north west,inner sep=2pt] at (-4.86,4.87) {$S$};
				}
				\newcommand{\Points}{%
					\fill[black] (0,0) circle[radius=1.1pt];
					\node[above left,inner sep=2pt] at (0,0) {$M$};
					\draw[localbox] (-4.43,-3.58) rectangle (-3.57,-2.72);
					\draw[localbox] (3.57,2.72) rectangle (4.43,3.58);
					\fill[black] (-4,-3.15) circle[radius=.65pt];
					\fill[black] (4,3.15) circle[radius=.65pt];
					\node[above right,inner sep=1.2pt] at (-4.30,-2.69) {$Q_i$};
					\node[above left,inner sep=1.2pt] at (4.4,3.64) {$Q_j$};
				}
				\begin{scope}
					\Frame{(a)\quad A connecting path inside $S$}
					\draw[guide] (-6.0,-3.15) -- (-4.46,-3.15);
					\draw[guide] (-6.0,3.15) -- (3.54,3.15);
					\draw[dim] (-5.95,-3.15) -- (-5.95,3.15)
					node[midway,fill=white,inner sep=.6pt] {$d_w$};
					% This lift uses |Delta x|=w/2, so the horizontal clearance attains
					% the lower bound for square boxes of half-width r.
					\draw[guide] (-4.43,-3.58) -- (-4.43,-4.32);
					\draw[black, {Stealth[length=1.6pt]}-{Stealth[length=1.6pt]},line width=.45pt]
					(-5,-4.18) -- (-4.43,-4.18);
					\node[anchor=west,inner sep=1.25pt,font=\scriptsize] at (-4.42,-4.18)
					{$\ge w/16-r$};
					\draw[guide] (0,-4.83) -- (0,-6.37);
					\draw[dim] (0,-5.65) -- (5,-5.65)
					node[midway,fill=white,inner sep=1pt] {$5w/16$};
					\draw[guide] (5,-5) -- (5,-5.85);
					\draw[dim] (0,-6.5) -- (7,-6.5)
					node[midway,fill=white,inner sep=1pt] {$7w/16$};
					\draw[fullpath] (-4,-3.15) -- (-2.72,-3.15) -- (-2.72,-2.13)
					-- (-1.71,-2.13) -- (-1.71,-1.43) -- (-.74,-1.43)
					-- (-.74,-.85) -- (.78,-.85) -- (.78,.66) -- (1.45,.66)
					-- (1.45,1.65) -- (2.48,1.65) -- (2.48,2.25)
					-- (3.13,2.25) -- (3.13,3.15) -- (4,3.15);
					\Points
				\end{scope}
				
				\begin{scope}[xshift=7.5cm]
					\Frame{(b)\quad A connecting path that leaves $S$}
					% Only the initial segment up to its first visit to the inner boundary
					% is needed for the escape event. The dashes show one continuation.
					\draw[fullpath] (-4,-3.15) -- (-3.15,-3.15) -- (-3.15,-3.98)
					-- (-2.28,-3.98) -- (-2.28,-4.46) -- (-1.38,-4.46) -- (-1.38,-5);
					\draw[remaining] (-1.38,-5) -- (-1.38,-5.64) -- (-.25,-5.64)
					-- (-.25,-6.14) -- (1.45,-6.14) -- (1.45,-5.71)
					-- (2.05,-5.71) -- (2.05,-4.18) -- (1.64,-4.18) -- (1.64,-2.26)
					-- (2.42,-2.26) -- (2.42,-.88) -- (1.98,-.88) -- (1.98,.63)
					-- (2.77,.63) -- (2.77,1.52) -- (3.40,1.52) -- (3.40,3.15) -- (4,3.15);
					\Points
					\fill[black] (-1.38,-5) circle[radius=1.9pt];
					\draw[black,line width=.5pt] (-1.51,-5.16) -- (-2.57,-6.03) -- (-2.98,-6.03);
					\node[anchor=east,text=black,align=right,inner sep=1pt,font=\scriptsize]
					at (-2.97,-6.03) {first hit on\\$\partial_{\mathrm{in}} S$};
				\end{scope}
			\end{tikzpicture}
			\caption{The dashed vertical sides of each panel are identified. Both $S$ and $S'$ are centered at $M$.}
			\label{fig:Q_itoQ_j}
		\end{figure}
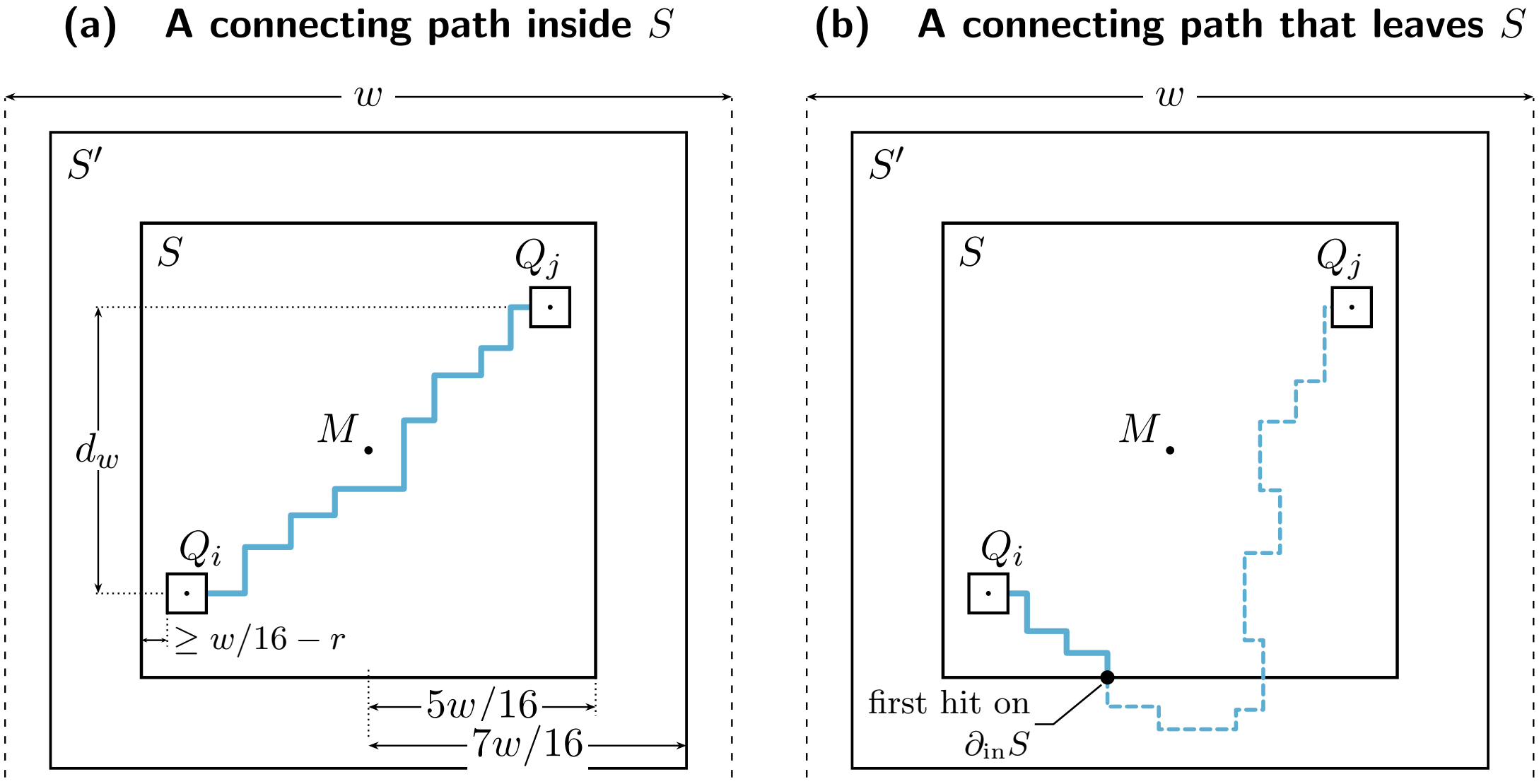

		For the second case, surround the center of $Q_i$ by squares of radii $w/128$ and $w/64$. Both lie in $S$ for large $w$.
		An escaping path connects $Q_i$ to the smaller boundary by a light-blue path, and the larger square supplies its buffer. Corollary~\ref{cor:arm} implies that this probability is at most $Ce^{-cw}$. Therefore,
		\begin{equation}\label{eq:cyl-plane}
			\mathbb P_{\mathrm{cyl},a,w}(Q_i\LB Q_j)
			\le C\mathbb P_{a\mathbb Z^2}(Q_i\LB Q_j)+Ce^{-cw}.
		\end{equation}
		Choose two nonnegative smooth functions $f_i,f_j$ such that $f_i\ge1$ on $Q_i$ and $f_j\ge1$ on $Q_j$ and their supports are contained in boxes with radius $2r$. For each fixed $w$, $f_i$ and $f_j$ can be chosen independently of all sufficiently small $a$, as translates of a fixed function. Define
		\[
		\Phi_a(f):=a^{15/8}\sum_{u\in a\mathbb Z^2}f(u)\sigma_u,\qquad \forall f\in C_c^{\infty}(\mathbb R^2).
		\]
		The concentric boxes of $Q_i$ and $Q_j$ with radius $8r$ are disjoint if $w$ is large. Proposition~\ref{prop:boxconnection} and \eqref{eq:covbound} give
		\begin{align*}
			\mathbb P_{a\mathbb Z^2}(Q_i\LB Q_j)
			&\le C(r/a)^{-15/4}\sum_{u\in Q_i,\,v\in Q_j}
			\operatorname{Cov}_{a\mathbb Z^2}(\sigma_u,\sigma_v)\\
			&\le C(r)\operatorname{Cov}_{a\mathbb Z^2}(\Phi_a(f_i),\Phi_a(f_j)).
		\end{align*}
		By \cite[Lemma~1]{CJN25} and Lemma~\ref{lem:Hdecay},
		\begin{equation}\label{eq:plane-decay}
			\limsup_{a\downarrow0}\mathbb P_{a\mathbb Z^2}(Q_i\LB Q_j)
			\le C(r)\exp[-m_1\sqrt w],
		\end{equation}
		where we have used that $Q_i$ and $Q_j$ have vertical separation at least $\sqrt w-O(r)$. Combining \eqref{eq:lower_bound_on_Cov}--\eqref{eq:plane-decay} and summing over the at most $(Cw)^2$ box pairs yields
		\[
		\tfrac12\limsup_{a\downarrow0}e^{-e_a(w)(d_w+t_w)}
		\le Cw^2\big[e^{-m_1\sqrt w}+e^{-cw}\big].
		\]
		If $\liminf_{a\downarrow0}e_a(w)=\infty$, there is nothing to prove at this $w$. Otherwise, taking logarithms along a subsequence realizing the liminf, we have
		\[
		\liminf_{a\downarrow0}e_a(w)\ge
		\frac{m_1\sqrt w-2\ln w-C_1}{\sqrt w+C_0\ln w}
		\]
		for all sufficiently large $w$. %where we have used $d_w\to\sqrt w$ and $t_w\to C_0\ln w$ as $a\downarrow0$.
        This completes the proof of the proposition since the right-hand side tends to $m_1$ as $w\to\infty$.
	\end{proof}
	
	\section{Counting all low-energy cylinder states}\label{sec:lowenergystates}

 Recall that $R_{a,w}(t) = \text{Tr}(e^{-t \mathcal{H}_{a,w}}).$ The following lemma can be thought of as mixing in logarithmic time. 
\begin{lemma}\label{lem:torus_doubling_estimate}
There exists $C_0>0$ such that for every sufficiently large $w$ and any integer $ C_0 \ln w <t \leq w$, and all $a \in(0,H_*^{\frac{8}{15}}]$,
\begin{equation}
			|R_{a,2w}(t)-R_{a,w}^2(t)|
		      \le Ce^{-cw}. 
		\end{equation}
\end{lemma}
    Using the triangle inequality and \eqref{eq:Rexpdecay} twice would yield exponential decay in $t$. To get an estimate with exponential decay in $w$ a symmetry argument is needed. 
\begin{proof}
By $\frac{\pi}{2}$ rotation symmetry and \eqref{eq:torusR}, 
\begin{align*}
  \lambda_0(a,w)^{\frac{t}{a}} R_{a,w}(t)= Z_{a}(w,t) = Z_{a}(t,w) = \lambda_0(a,t)^{\frac{w}{a}} R_{a,t}(w). 
\end{align*}
Using this relation three times gives
\begin{align}
    \frac{R_{a,2w}(t)}{R_{a,w}(t)^2}= \frac{R_{a,t}(2w)}{R_{a,t}(w)^2} \left( \frac{R_{a,2w}(w)}{R_{a,w}(2w)} \right)^{\frac{t}{w}}. 
\end{align}
By \eqref{eq:Rexpdecay}, all four $R$s on the right-hand side satisfy $0\leq R-1 \leq e^{-cw}$, hence for $t\leq w$
\begin{align}
    (1+e^{-cw})^{-3} \leq    \frac{R_{a,2w}(t)}{R_{a,w}(t)^2} \leq     (1+e^{-cw})^{2}.
\end{align}
Since $(1+x)^{-3} \geq 1-3x$ and $(1+x)^2 \leq 1 +3x$, for $x \in [0,1]$, 
\begin{align}
   \abs{\frac{R_{a,2w}(t)}{R_{a,w}(t)^2} -1} \leq     3e^{-cw}.
\end{align}
Taking $C_0$ so large that $R_{a,w}(t)^2 \leq 2$ by Lemma \ref{lemma:semigroup_mixing} whenever $t \geq C_0 \ln(w)$ yields the lemma. 
\end{proof}  
	Recall that the eigenvalues of $\mathcal{H}_{a,w}$ are
	\[
	0=E_0(a,w)<E_1(a,w)\le E_2(a,w)\le\cdots,
	\]
	listed with multiplicity. Let
	\[
	N_{a,w}(y):=\#\{j\ge0:E_j(a,w)\le y\}.
	\]
The following proposition shows that on the infinite cylinder of width $w$ with lattice spacing $a$, there are only linearly many states with energy strictly below $2m_1$.  %\FRK{The proof and notation follows \cite{OAI26}.}
	\begin{proposition}\label{prop:count}
		For each $y\in(0,2m_1)$, there are $w_0\in\mathbb N$ and $C=C(y)\in(0,\infty)$ such that
		\[
		\limsup_{a\downarrow0}N_{a,w}(y)\le C w,\qquad
		\forall w\in\{2^kw_0:k\in\mathbb N\cup\{0\}\}.
		\]
	\end{proposition}

	\begin{proof}
    		Fix $y_1$ and $\gamma$ such that 
		$
		0<y<y_1<2\gamma<2m_1,
		$
    	and let 
		\[
		D:=\lfloor\sqrt w\rfloor,\qquad t_0:=\lfloor\sqrt D\rfloor ,\qquad b_w:=D^{-1/8}.
		\]
		%Thus $R_{a,w}^2(t)\le2$ for all sufficiently large $w$. Using $|e^x-1|\le e^{|x|}|x|$, we get
		%\begin{equation}\label{eq:doubleR}
		%	|R_{a,2w}(t)-R_{a,w}^2(t)|
	%		=R_{a,w}^2(t)|e^{\delta_{a,w}(t)}-1|\le Ce^{-cw}
	%	\end{equation}
	%	for all $t\in[t_0,D]$, all large $w$, and $a^{15/8}\in(0,H_*]$.
		Proposition~\ref{prop:bottom} gives
		$
		e_a(w)\ge\gamma
		$
		for all sufficiently large $w$ and all sufficiently small $a$
		(which may depend on $w$). Increase the minimum width so that
		$y_1+b_w<2\gamma$.

		For $y\le z\le y_1$, let $Q:=Q_{D,z}$ be the polynomial constructed
		in Appendix~\ref{app:cutoff}. Write
		\begin{equation}\label{eq:coeff}
			Q(x)=\sum_{n=t_0}^D c_nx^n,\qquad
			\sum_n|c_n|\le3^D,\qquad \varepsilon_D=Ce^{-cD^{3/4}}.
		\end{equation}
		Lemma \ref{lem:cutoff} states that
		\begin{equation}\label{eq:poly}
			\begin{aligned}
				Q(e^{-E})&\in [0,1], && \forall E \geq 0,\\
				Q(e^{-E})&\ge1-\varepsilon_D, && \forall E\in[0,z],\\
				Q(e^{-E})&\le\varepsilon_D e^{-t_0E}, && \forall E\ge z+b_w.
			\end{aligned}
		\end{equation}
        This polynomial is the key to the proof as it allows us to obtain information about the state counts $N_{a,w}$ and $N_{a,2w}$ from $R_{a,w}$ and $R_{a,2w}$. %The specific implementation here uses \cite{OAI26}, but the trick has many precursors in the literature going back to Karamata, Freud and Stef–Tenenbaum, see \cite[p.14]{ST01}.
        
		Write the energies at width $w$ as $E_i$, and those at width $2w$
		as $\widetilde E_j$. Define
		\[
		S_{2w}:=\sum_j Q(e^{-\widetilde E_j}),\qquad
		S_{\mathrm{pair}}:=\sum_{i,j}Q(e^{-(E_i+E_j)}).
		\]
		Then
		\[
		S_{2w}=\sum_n c_n R_{a,2w}(n),\qquad
		S_{\mathrm{pair}}=\sum_n c_n R_{a,w}^2(n).
		\]
		Thus, since $Q$ has no monomials of degree less than $t_0 = \lfloor w^{\frac{1}{4}} \rfloor,$ Lemma \ref{lem:torus_doubling_estimate} and \eqref{eq:coeff} imply that for $w$ large enough, 
		\begin{equation}\label{eq:pairdiff}
			|S_{2w}-S_{\mathrm{pair}}|\le C3^D e^{-cw}\le C_1 e^{-c_1w}.
		\end{equation}
		By \eqref{eq:poly},
		\begin{equation}\label{eq:S_2wlower}
			S_{2w}\ge(1-\varepsilon_D)N_{a,2w}(z).
		\end{equation}
		On the other hand,
		\begin{equation}\label{eq:pairupper}
			\begin{aligned}
				S_{\mathrm{pair}}
				&=\sum_{E_i+E_j<z+b_w} Q(e^{-(E_i+E_j)})
				+\sum_{E_i+E_j\ge z+b_w} Q(e^{-(E_i+E_j)})\\
				&\le 2N_{a,w}(z+b_w)+\varepsilon_D\sum_{i,j}e^{-t_0(E_i+E_j)}\\
				&=2N_{a,w}(z+b_w)+\varepsilon_D R_{a,w}^2(t_0),
			\end{aligned}
		\end{equation}
		where the inequality follows from \eqref{eq:poly} and the fact that every pair with $E_i+E_j<z+b_w<2\gamma$ has a vacuum component (i.e., $E_iE_j=0$). Combining \eqref{eq:pairdiff}--\eqref{eq:pairupper} gives
		\[
		(1-\varepsilon_D)N_{a,2w}(z)\le 2N_{a,w}(z+b_w)
		+\varepsilon_D R_{a,w}^2(t_0)+C_1e^{-c_1w}.
		\]
		It follows from Lemma \ref{lemma:semigroup_mixing} that % \eqref{eq:logRbound}, $\ln R_{a,w}(t_0)\le C_1wt_0e^{-c_1t_0}$.
		% we have
		\[
		R_{a,w}^2(t_0)\le2,\qquad C_1e^{-c_1w}\le\varepsilon_D\le\tfrac12, \qquad \forall \text{ sufficiently large }w.
		\]
		Since $N_{a,w}(z+b_w)\ge1$,
		\begin{align*}
			N_{a,2w}(z)&\le\frac{2N_{a,w}(z+b_w)+3\varepsilon_D}{1-\varepsilon_D}\\
			&\le 2N_{a,w}(z+b_w)\frac{1+\tfrac32\varepsilon_D}{1-\varepsilon_D}
			\le 2(1+5\varepsilon_D)N_{a,w}(z+b_w).
		\end{align*}
		Therefore,
		\begin{equation}\label{eq:doubleN}
			N_{a,2w}(z)\le2(1+Ce^{-cD^{3/4}})N_{a,w}(z+b_w)
		\end{equation}
		for all $z\in[y,y_1]$, all large $w$, and all sufficiently small $a$ depending on $w$.
        The rest of the proof consists of iterating this estimate dyadically.

        %\todo[inline]{I also hope to simplify this. It is sort of obvious from combining \eqref{eq:doubleN} and \eqref{eq:logRbound}. But I converge towards taking $w_0=1$ as this will simplify things. }
		
		Choose $w_0$ large so that \eqref{eq:doubleN} holds. Define
		\[
		w_j:=2^jw_0,\quad D_j:=\lfloor\sqrt{w_j}\rfloor,\quad
		b_j:=D_j^{-1/8},\quad \varepsilon_j:=Ce^{-cD_j^{3/4}}.
		\]
		Since $D_j\ge\tfrac12\sqrt{w_j}$ for all large $w_0$,
		\[
		\sum_{j\ge0}b_j\le\sum_{j\ge0}
		\left(\tfrac12\right)^{-1/8}(2^jw_0)^{-1/16}
		=\frac{2^{1/8}}{1-2^{-1/16}}w_0^{-1/16}.
		\]
		We enlarge $w_0$ if necessary so that this sum is less than $y_1-y$. Since $\sum_j\varepsilon_j<\infty$,
		\[
		K:=\prod_{j\ge0}(1+\varepsilon_j)<\infty.
		\]
		For a fixed target width $w_k=2^kw_0$, define
		\[
		z_j^{(k)}:=y+\sum_{\ell=j}^{k-1}b_\ell,\qquad 0\le j\le k.
		\]
		Then $z_k^{(k)}=y$ and $z_j^{(k)}=z_{j+1}^{(k)}+b_j\in[y,y_1)$ for $0\le j<k$. Apply \eqref{eq:doubleN} with $z=z_{j+1}^{(k)}$ and multiply the resulting $k$ inequalities to obtain
		\begin{equation}\label{eq:Natw_kandw_0}
			N_{a,w_k}(y)\le2^k\prod_{j=0}^{k-1}(1+\varepsilon_j)
			N_{a,w_0}(z_0^{(k)})\le2^k K N_{a,w_0}(y_1), \qquad \forall \text{ sufficiently small } a.
		\end{equation}
	    Note that only finitely many widths are involved here, so we may take $a$ below the minimum of their mesh thresholds. Each state with energy at most $y_1$ contributes at least $e^{-w_0y_1}$ to $R_{a,w_0}(w_0)$. Lemma \ref{lemma:semigroup_mixing} gives that for $w_0$ sufficiently large,
		\[
		N_{a,w_0}(y_1)\le e^{w_0y_1}R_{a,w_0}(w_0)
		\le 2e^{w_0y_1}=:K_1.
		\]
		Plugging this into \eqref{eq:Natw_kandw_0}, we obtain
		\[
		\limsup_{a\downarrow0}N_{a,w_k}(y)\le KK_1\cdot 2^k
		=\frac{KK_1}{w_0}w_k. \qedhere
		\]
	\end{proof}

	\section{The continuum spectral measure has finitely many low masses}\label{sec:continuum}
	The primary goal of this section is to prove the following proposition, which establishes the main theorem for $h=1$. The route taken follows \cite{OAI26}, which was inspired by \cite{haag1965does,buchholz1986causal}. 
	\begin{proposition}\label{prop:finite}
		For each $\lambda \in (m_1,2m_1)$, the set $\operatorname{supp}(\rho)\cap[m_1,\lambda]$ is finite.
	\end{proposition}

    	Let $F$ be a bounded observable depending on the rows at heights $0,a,\ldots,Ma$,
	where $M\in\mathbb N$. Define
	\[
	A_F(s,s'):=\lambda_0^{-M}(a,w)
	\sum_{s_1,\ldots,s_{M-1}}F(s_0,\ldots,s_M)
	\prod_{j=0}^{M-1}T_{a,w}(s_j,s_{j+1}),\text{ with } s_0:=s, s_M:=s'.
	\]
	The entries of $A_F$ satisfy
	$|A_F(s,s')|\le\|F\|_\infty \widehat T_{a,w}^M(s,s')$.
	So for any vector $v$,
	\[
	|A_Fv|\le\|F\|_\infty \widehat T_{a,w}^M|v|,
	\qquad |v|:=(|v_1|,|v_2|,\ldots).
	\]
	Since  $\widehat T_{a,w}\Omega=\Omega$, the operator norm $\|\widehat T^M\|=1$.
	Thus $\|A_F\|\le\|F\|_\infty$.
	
	\begin{lemma}\label{lem:observable}
		We have
		\[
		\langle F\rangle_{\mathrm{cyl},a,w}=\langle \Omega,A_F\Omega\rangle,
		\]
		where $\langle \cdot,\cdot\rangle$ denotes the inner product.
	\end{lemma}
	\begin{proof}
		By \eqref{eq:markov},
		\begin{align*}
			\mu_{\mathrm{cyl},a,w}(s_0,\ldots,s_M)=\pi(s_0)\prod_{j=0}^{M-1}P(s_j,s_{j+1})
			=\Omega(s_0)\Omega(s_M)\prod_{j=0}^{M-1}\widehat T_{a,w}(s_j,s_{j+1}).
		\end{align*}
		Therefore,
		\begin{align*}
			\langle F\rangle_{\mathrm{cyl},a,w}
			&=\sum_{s_0,\ldots,s_M}F(s_0,\ldots,s_M)\mu_{\mathrm{cyl},a,w}(s_0,\ldots,s_M)\\
			&=\sum_{s_0,\ldots,s_M}F(s_0,\ldots,s_M)
			\left(\prod_{j=0}^{M-1}\widehat T_{a,w}(s_j,s_{j+1})\right)\Omega(s_0)\Omega(s_M)\\
			&=\sum_{s_0,s_M}A_F(s_0,s_M)\Omega(s_0)\Omega(s_M)=\langle \Omega,A_F\Omega\rangle.\qedhere
		\end{align*}
	\end{proof}

	Let $\ell\in\mathbb N$ and
	\[
	0\not\equiv g\in C_c^\infty((0,\ell)),\quad 0 \not \equiv q\in C_c^\infty(\mathbb R),
	\quad g\ge0,\quad q\ge0,\quad f(x,t):=q(x)g(t).
	\]
    
	We always pick $w$ sufficiently large that $\supp(q)\subset (-w/2,w/2)$, so that $f$ can be regarded as a function on $(\mathbb R/w\mathbb Z)\times(0,\ell)$. Define the cut-off function
	\[
	\chi_w(x):=\begin{cases}
		-w,&x\le-w,\\
		x,&-w\le x\le w,\\
		w,&x\ge w.
	\end{cases}
	\]

	Let
	\begin{equation}\label{eq:center}
		X_f:=\Phi_a(f),\quad F_w:=\chi_w(X_f),\quad
		c_{a,w}:=\langle\Omega,A_{F_w}\Omega\rangle,\quad
		v_{a,w}:=A_{F_w}\Omega-c_{a,w}\Omega.
	\end{equation}
	Recall that $\Omega$ is the vacuum state and $A_F$ is defined above Lemma~\ref{lem:observable}. Consider the complex row Hilbert space
	\[
	\mathscr H:=\ell^2(\{-1,+1\}^{\mathbb L_{a,w}}),\qquad
	\langle\psi,\varphi\rangle:=\sum_s\overline{\psi(s)}\varphi(s).
	\]
	Define
	\[
	(\tau_b s)(x):=s(x-b),\qquad U_b(s):=\tau_b s,\qquad
	b\in\mathbb L_{a,w}.
	\]
	$U_b$ may also act on functions by $(U_b\psi)(s):=\psi(\tau_{-b}s)$. Then it is easy to see that
	\[
	U_bU_c=U_{b+c},\qquad U_b^{-1}=U_{-b},\qquad
	\langle U_b\psi,U_b\varphi\rangle=\langle\psi,\varphi\rangle.
	\]
	Thus $U_b$ is a unitary transformation with $U_b^*=U_{-b}$. The definition of the transfer matrix in \eqref{eq:T_awdef} gives
	$T_{a,w}(\tau_b s,\tau_b s')=T_{a,w}(s,s')$. Moreover, writing $T=T_{a,w}$,
	\begin{align}\label{eq:translate}
			(U_bTU_b^{-1}\psi)(s)
			&=(TU_b^{-1}\psi)(\tau_{-b}s)
			=\sum_{s'}T(\tau_{-b}s,s')(U_b^{-1}\psi)(s')=\sum_{s'}T(\tau_{-b}s,s')\psi(\tau_b s')\nonumber\\
			&=\sum_{s''}T(\tau_{-b}s,\tau_{-b}s'')\psi(s'')=(T\psi)(s).
	\end{align}
	Therefore $U_bTU_b^{-1}=T$. It follows that $U_b$ commutes with $\widehat T=\widehat T_{a,w}$, its scaled logarithm $\mathcal{H}_{a,w}$, and all energy projections $P_E$. The identity $\widehat T\Omega=\Omega$ implies
	$\widehat T(U_b\Omega)=U_b\widehat T\Omega=U_b\Omega$. Therefore $U_b\Omega=\Omega$ by uniqueness of the Perron--Frobenius vector.
	
	Allowed momenta are
	\[
	p\in\frac{2\pi}{w}\mathbb Z\cap[-\pi/a,\pi/a).
	\]
	Define the momentum projection and its positive spectral measure by
\begin{equation}\label{eq:Pi_pandnu}
		\Pi_p:=\frac aw\sum_{b\in a\mathbb Z/w\mathbb Z}e^{-ipb}U_b,\qquad
		\nu_{a,w,p}:=w\sum_E\|P_E\Pi_pv_{a,w}\|^2\delta_{e^{-E}}.
	\end{equation}
A central step in this section which is finally achieved in Lemma \ref{lem:test} is to identify the limit of $\nu_{a,w,p}$ as $a \downarrow 0$ and $w \to \infty$.

	It is elementary to check that $\Pi_p^*=\Pi_p$ (using $U_b^*=U_{-b}$), $\Pi_p^2=\Pi_p$, and $U_b\Pi_p=e^{ipb}\Pi_p$. The latter implies that
	\[
	\operatorname{range}(\Pi_p)=
	\{\psi\in\mathscr H:U_b\psi=e^{ipb}\psi,\ \forall b\in a\mathbb Z/w\mathbb Z\}.
	\]
	If $\psi\in\operatorname{range}(\Pi_p)$ and $\varphi\in\operatorname{range}(\Pi_{p'})$, then, using $U_a^*=U_{-a}$,
	\[
	\langle\psi,\varphi\rangle=\langle U_a\psi,U_a\varphi\rangle
	=\langle e^{ipa}\psi,e^{ip'a}\varphi\rangle
	=e^{ia(p'-p)}\langle\psi,\varphi\rangle.
	\]
	This implies $\operatorname{range}(\Pi_p)\perp\operatorname{range}(\Pi_{p'})$ if $p\not\equiv p'\pmod{2\pi/a}$. We also have
	$\sum_{p\ \mathrm{allowed}}\Pi_p=\mathrm{Id}$. Therefore
	\begin{equation}\label{eq:Hdecomposition}
			\mathscr H=\bigoplus_{p\ \mathrm{allowed}}\operatorname{range}(\Pi_p).
	\end{equation}

	Let $F^{(b,n)}$ be the observable obtained from $F$ by translation by $(b,n)$, and write $F^\theta$ for reflection with respect to the row $t=0$. For example, if $F$ depends on rows $s_0,\ldots,s_M$, then for $\sigma\in\{-1,+1\}^{\mathbb L_{a,w}\times a\mathbb Z}$,
	\[
	F^{(b,0)}(\sigma)=F(\tau_{-b}s_0,\ldots,\tau_{-b}s_M),\qquad
	F^\theta(\sigma)=F(s_0,s_{-1},\ldots,s_{-M}).
	\]

	\begin{lemma}\label{lem:moments}
		For each $n\in\mathbb N\cup\{0\}$,
		\[
		\int x^n\,\nu_{a,w,p}(dx)
		=a\sum_{b\in\mathbb L_{a,w}}e^{-ipb}
		\operatorname{Cov}_{\mathrm{cyl},a,w}(F_w^\theta,F_w^{(b,n)}),
		\]
		where
		\[
		\operatorname{Cov}_{\mathrm{cyl},a,w}(F_w^\theta,F_w^{(b,n)})
		=\langle v_{a,w},e^{-n\mathcal{H}_{a,w}}U_bv_{a,w}\rangle.
		\]
	\end{lemma}
	\begin{proof}
		Since $U_b$ commutes with $\mathcal{H}_{a,w}$, $\Pi_p$ commutes with $\mathcal{H}_{a,w}$.
		The spectral theorem gives
		\[
		\mathcal{H}_{a,w}=\sum_E E P_E,\qquad e^{-n\mathcal{H}_{a,w}}=\sum_E e^{-nE}P_E.
		\]
		Since $P_E^*=P_E^2=P_E$,
		$\|P_E\Pi_pv_{a,w}\|^2=\langle\Pi_pv_{a,w},P_E\Pi_pv_{a,w}\rangle$.
		Therefore,
		\begin{equation}\label{eq:spectralmoment}
			\begin{aligned}
				\int x^n\,\nu_{a,w,p}(dx)
				&=w\sum_E e^{-nE}\|P_E\Pi_pv_{a,w}\|^2\\
				&=w\sum_E e^{-nE}\langle\Pi_pv_{a,w},P_E\Pi_pv_{a,w}\rangle\\
				&=w\Big\langle\Pi_pv_{a,w},\sum_E e^{-nE}P_E\Pi_pv_{a,w}\Big\rangle\\
				&=w\langle\Pi_pv_{a,w},e^{-n\mathcal{H}_{a,w}}\Pi_pv_{a,w}\rangle\\
				&=w\langle v_{a,w},e^{-n\mathcal{H}_{a,w}}\Pi_pv_{a,w}\rangle\\
				&=a\sum_{b\in\mathbb L_{a,w}}e^{-ipb}
				\langle v_{a,w},e^{-n\mathcal{H}_{a,w}}U_bv_{a,w}\rangle.
			\end{aligned}
		\end{equation}
		Writing $A:=A_{F_w}$, with $A_{F_w}$ defined above Lemma~\ref{lem:observable}, we claim
		\[
		A_{F_w^{(b,0)}}=U_bAU_{-b},\qquad A_{F_w^\theta}=A^*,\qquad
		A_{F_w^\theta F_w^{(b,n)}}=A^*e^{-n\mathcal{H}_{a,w}}U_bAU_{-b}.
		\]
		Write $\widehat T:=\widehat T_{a,w}$ and use row indices $M=\ell/a$, $N=n/a$. With $s_0=s$, $s_M=s'$, we have
		\begin{equation}\label{eq:translatedA}
			\begin{aligned}
				A_{F_w^{(b,0)}}(s,s')
				&=\sum_{s_1,\ldots,s_{M-1}}F_w^{(b,0)}(s_0,\ldots,s_M)
				\prod_{j=0}^{M-1}\widehat T(s_j,s_{j+1})\\
				&=\sum_{s_1,\ldots,s_{M-1}}F_w(\tau_{-b}s_0,\ldots,\tau_{-b}s_M)
				\prod_{j=0}^{M-1}\widehat T(s_j,s_{j+1})\\
				&=\sum_{s_1,\ldots,s_{M-1}}F_w(\tau_{-b}s_0,\ldots,\tau_{-b}s_M)
				\prod_{j=0}^{M-1}\widehat T(\tau_{-b}s_j,\tau_{-b}s_{j+1}).
			\end{aligned}
		\end{equation}
		A computation similar to \eqref{eq:translate} gives
		\begin{align*}
			(U_bAU_{-b}\psi)(s)
			&=\sum_{s''}A(\tau_{-b}s,\tau_{-b}s'')\psi(s'')\\
			&=\sum_{s''}A_{F_w^{(b,0)}}(s,s'')\psi(s'')
			=(A_{F_w^{(b,0)}}\psi)(s).
		\end{align*}
		This proves $A_{F_w^{(b,0)}}=U_bAU_{-b}$.
		
		For the second identity, take $s_{-M}=s$, $s_0=s'$ and set $\eta_j=s_{-M-j}$. By symmetry of $\widehat T$,
		\begin{equation}\label{eq:reflectedA}
			\begin{aligned}
				A_{F_w^\theta}(s,s')
				&=\sum_{s_{-M+1},\ldots,s_{-1}}F_w(s_0,s_{-1},\ldots,s_{-M})
				\prod_{j=-M}^{-1}\widehat T(s_j,s_{j+1})\\
				&=\sum_{\eta_{-M+1},\ldots,\eta_{-1}}F_w(\eta_{-M},\eta_{-M+1},\ldots,\eta_0)
				\prod_{j=-M}^{-1}\widehat T(\eta_{-M-j},\eta_{-M-j-1})\\
				&=\sum_{\eta_{-M+1},\ldots,\eta_{-1}}F_w(\eta_{-M},\eta_{-M+1},\ldots,\eta_0)
				\prod_{j=-M}^{-1}\widehat T(\eta_j,\eta_{j+1})\\
				&=A_{F_w}(s',s)=A_{F_w}^*(s,s'),
			\end{aligned}
		\end{equation}
		where the last equality follows because $A_{F_w}$ is a real matrix (since $F_w$ is real-valued).
		
		Since the transfer matrix $\widehat T_{a,w}$ is time-homogeneous, \eqref{eq:translatedA} implies, with $s_N=s$, $s_{N+M}=s'$,
		\begin{equation}\label{eq:shiftedA}
			A_{F_w^{(b,n)}}(s,s')
			=\sum_{s_{N+1},\ldots,s_{N+M-1}}
			F_w(\tau_{-b}s_N,\ldots,\tau_{-b}s_{N+M})
			\prod_{j=N}^{N+M-1}\widehat T(s_j,s_{j+1}).
		\end{equation}
		For the third identity, with $s_{-M}=s$, $s_{N+M}=s'$,
		\begin{align*}
			A_{F_w^\theta F_w^{(b,n)}}(s,s')
			&=\sum_{s_{-M+1},\ldots,s_{N+M-1}}
			F_w(s_0,s_{-1},\ldots,s_{-M})\\[-2pt]
			&\qquad{}\times F_w(\tau_{-b}s_N,\ldots,\tau_{-b}s_{N+M})
			\prod_{j=-M}^{N+M-1}\widehat T(s_j,s_{j+1})\\
			&=\big(A_{F_w^\theta}\widehat T^N A_{F_w^{(b,n)}}\big)(s,s')\\
			&=\big(A^*e^{-n\mathcal{H}_{a,w}}U_bAU_{-b}\big)(s,s'),
		\end{align*}
		where the second equality follows from \eqref{eq:reflectedA} and \eqref{eq:shiftedA}. This proves the claim.
		
		Lemma~\ref{lem:observable} and the claim give
		\begin{align*}
			\langle F_w^\theta F_w^{(b,n)}\rangle_{\mathrm{cyl},a,w}
			&=\langle\Omega,A_{F_w^\theta F_w^{(b,n)}}\Omega\rangle
			=\langle\Omega,A^*e^{-n\mathcal{H}_{a,w}}U_bAU_{-b}\Omega\rangle\\
			&=\langle A\Omega,e^{-n\mathcal{H}_{a,w}}U_bA\Omega\rangle\\
			&=\langle v_{a,w}+c_{a,w}\Omega,
			e^{-n\mathcal{H}_{a,w}}U_b(v_{a,w}+c_{a,w}\Omega)\rangle\\
			&=\langle v_{a,w}+c_{a,w}\Omega,
			e^{-n\mathcal{H}_{a,w}}U_bv_{a,w}+c_{a,w}\Omega\rangle\\
			&=c_{a,w}^2+\langle v_{a,w},e^{-n\mathcal{H}_{a,w}}U_bv_{a,w}\rangle,
		\end{align*}
		where we used \eqref{eq:center}, $\langle v_{a,w},\Omega\rangle=0$, and the fact that both $e^{-n\mathcal{H}_{a,w}}$ and $U_b$ fix $\Omega$.
		Lemma~\ref{lem:observable} and the claim also give
		\begin{align*}
			\langle F_w^\theta\rangle_{\mathrm{cyl},a,w}
			&=\langle\Omega,A_{F_w^\theta}\Omega\rangle
			=\langle\Omega,A^*\Omega\rangle
			=\langle A\Omega,\Omega\rangle=c_{a,w},\\
			\langle F_w^{(b,n)}\rangle_{\mathrm{cyl},a,w}
			&=\langle\Omega,A_{F_w^{(b,n)}}\Omega\rangle
			=\langle\Omega,U_bAU_{-b}\Omega\rangle\\
			&=\langle U_{-b}\Omega,A\Omega\rangle
			=\langle\Omega,A\Omega\rangle=c_{a,w}.
		\end{align*}

		Therefore,
		\[
		\operatorname{Cov}_{\mathrm{cyl},a,w}(F_w^\theta,F_w^{(b,n)})
		=\langle v_{a,w},e^{-n\mathcal{H}_{a,w}}U_bv_{a,w}\rangle.
		\]
		Together with~\eqref{eq:spectralmoment}, this completes the proof of the lemma.
	\end{proof}
	
	Let
	\[
	C_f(b,n):=\operatorname{Cov}_{\mathbb R^2}
	\bigl(\Phi(f^\theta),\Phi(f_{b,n})\bigr),
	\text{ with } f^\theta(x,t):=f(x,-t), f_{b,n}(x,t):=f(x-b,t-n),
	\]
	be the continuum covariance.
	
	\begin{lemma}\label{lem:continuum}
		Let $I\subset \mathbb R$ be a compact interval of positive length. Then, for every
		$n\in\mathbb N\cup\{0\}$,
		\[
		\lim_{w\to\infty}\limsup_{a\downarrow0}
		\max_{p\in\frac{2\pi}{w}\mathbb Z\cap I}
		\left|\int x^n\,\nu_{a,w,p}(dx)
		-\int_{\mathbb R}e^{-ipb}C_f(b,n)\,db\right|=0.
		\]
	\end{lemma}
	
	\begin{proof}
		Fix $n\ge0$ and use representatives $-w/2\le b<w/2$ in Lemma~\ref{lem:moments}. The observables $F_w^\theta$ and $F_w^{(b,n)}$ have a common lift with horizontal extent at most $w/2+\operatorname{diam}(\supp (q))$ and vertical extent at most $n+2\ell$. For sufficiently large $w$, both are at most $3w/4$.
		
		Apply Lemma~\ref{lem:comparison} to $F_w^\theta$, $F_w^{(b,n)}$ and
		$F_w^\theta F_w^{(b,n)}$. Since $\|F_w\|_\infty\le w$, we get
		\begin{equation}\label{eq:cylplanediff}
			\left|\operatorname{Cov}_{\mathrm{cyl},a,w}(F_w^\theta,F_w^{(b,n)})
			-\operatorname{Cov}_{a\mathbb Z^2}(F_w^\theta,F_w^{(b,n)})\right|
			\le Cw^2e^{-cw}
		\end{equation}
		for all large $w$ and $a^{15/8}\in(0,H_*]$.
		
		By \cite[Lemma~1]{CJN25} (more precisely, equation (38) there), we have
		\begin{equation}\label{eq:4thmoment}
			\sup_{a\in(0,1]}\mathbb E_{a\mathbb Z^2}|\Phi_a(h)|^4<\infty,
			\qquad \forall h\in C_c^\infty(\mathbb R^2).
		\end{equation}

		Let $X:=\Phi_a(h),Y:=\Phi_a(h')$ for some $h,h'\in C_c^\infty(\mathbb R^2)$. We have
		\[
		|XY-\chi_w(X)\chi_w(Y)|\le |XY|
		\bigl(\ind{\{|X|>w\}}+\ind{\{|Y|>w\}}\bigr).
		\]
		The H\"older and Markov inequalities give
		\[
		\mathbb E_{a\mathbb Z^2}[|XY|\ind{\{|X|>w\}}]
		\le (\mathbb E|X|^4)^{1/4}(\mathbb E|Y|^4)^{1/4}
		\mathbb P(|X|>w)^{1/2}\le Cw^{-2}.
		\]
		The other tail is the same. For the mean, we have
		\[
		\left|\mathbb E_{a\mathbb Z^2}X-\mathbb E_{a\mathbb Z^2}\chi_w(X)\right|
		\le\mathbb E[|X|\ind{\{|X|>w\}}]
		\le(\mathbb E|X|^4)^{1/4}\mathbb P(|X|>w)^{3/4}\le Cw^{-3}.
		\]
		Therefore,
		\begin{equation}\label{eq:covcutoffdiff}
			\left|\operatorname{Cov}_{a\mathbb Z^2}(X,Y)
			-\operatorname{Cov}_{a\mathbb Z^2}(\chi_w(X),\chi_w(Y))\right|
			\le Cw^{-2}.
		\end{equation}
	
		Define the $a\mathbb Z^2$ covariance
		\[
		C_a(b,n):=\operatorname{Cov}_{a\mathbb Z^2}
		\bigl(\Phi_a(f^\theta),\Phi_a(f_{b,n})\bigr),
		\]
		with $f^\theta$ and $f_{b,n}$ defined right above the lemma.
		Lemma~\ref{lem:moments}, \eqref{eq:cylplanediff} and \eqref{eq:covcutoffdiff} imply
		\begin{equation}\label{eq:momentminussum}
			\left|\int x^n\,\nu_{a,w,p}(dx)
			-a\sum_{b\in\mathbb L_{a,w}}e^{-ipb}C_a(b,n)\right|
			\le Cw^3e^{-cw}+Cw^{-1}
		\end{equation}
		for all large $w$ and $a^{15/8}\in(0,H_*]$.
		We may define $C_a(b,n)$ for $b\in[-w/2,w/2]$ by evaluating the translated smooth function $f_{b,n}$ at the lattice sites.
		Smoothness of $f$ implies $\|f_{b,n}-f_{b',n}\|_\infty\le C|b-b'|$.
		Since the union of the supports of these translates for $|b| \leq w/2$ is bounded,
		\[
		\operatorname{Var}_{a\mathbb Z^2}\bigl(\Phi_a(f_{b,n}-f_{b',n})\bigr)
		\le C_w|b-b'|^2,\qquad \forall |b|,|b'|\le w/2,
		\]
		for all small $a$.
		
		The Cauchy--Schwarz inequality gives
		\begin{align*}
			|C_a(b,n)-C_a(b',n)|
			&=\left|\operatorname{Cov}_{a\mathbb Z^2}
			\bigl(\Phi_a(f^\theta),\Phi_a(f_{b,n}-f_{b',n})\bigr)\right|\\
			&\le\sqrt{\operatorname{Var}_{a\mathbb Z^2}(\Phi_a(f^\theta))
				\operatorname{Var}_{a\mathbb Z^2}(\Phi_a(f_{b,n}-f_{b',n}))}\\
			&\le C'_w|b-b'|,\qquad \forall |b|,|b'|\le w/2,
		\end{align*}
		for all small $a$.
		By \cite[Lemma~1]{CJN25}, $C_a(b,n)\rightarrow C_f(b,n)$ for each fixed $b$. Together with the preceding equicontinuity estimate, a finite $\varepsilon$-net argument (or the Arzel\`a--Ascoli theorem) gives
		\[
		\gamma_a(w):=\sup_{|b|\le w/2}|C_a(b,n)-C_f(b,n)|
		\longrightarrow0\quad\text{as }a\downarrow0,\qquad\text{for all large }w.
		\]
		Therefore,
		\begin{equation}\label{eq:disminusconcov}
			a\sum_{-w/2\le b<w/2}|C_a(b,n)-C_f(b,n)|
			\le w\gamma_a(w)\longrightarrow0
			\quad\text{as }a\downarrow0,\qquad\text{for all large }w.
		\end{equation}
		Let $P:=\sup_{p\in I}|p|$ and $B_w:=\sup_{|b|\le w/2}|C_f(b,n)|$.
		Then
		\[
		|e^{-ipb}-e^{-ipb'}|
		=\left|p\int_b^{b'}e^{-ipx}\,dx\right|\le P|b-b'|,
		\qquad \forall p\in I;
		\]
		\begin{align*}
			&|e^{-ipb}C_f(b,n)-e^{-ipb'}C_f(b',n)|\\
			&\qquad\le |e^{-ipb}C_f(b,n)-e^{-ipb}C_f(b',n)|
			+|e^{-ipb}C_f(b',n)-e^{-ipb'}C_f(b',n)|\\
			&\qquad\le C'_w|b-b'|+B_wP|b-b'|,
			\qquad \forall |b|,|b'|\le w/2,\quad p\in I.
		\end{align*}
		By writing the following Riemann integral as a sum over intervals of length $a$ and integrating the preceding Lipschitz estimate over each interval of length $a$, we have, for all small $a$,
		\begin{equation}\label{eq:riemanndiff}
			\sup_{p\in I}\left|
			a\sum_{-w/2\le b<w/2}e^{-ipb}C_f(b,n)
			-\int_{-w/2}^{w/2}e^{-ipb}C_f(b,n)\,db\right|
			\le wa(C'_w+B_wP).
		\end{equation}
		By Lemma~\ref{lem:Hdecay}, we have
		$|C_f(b,n)|\le Ce^{-m_1|b|}$ for all large $|b|$. Thus
		\[
		\left|\int_{|b|\ge w/2}e^{-ipb}C_f(b,n)\,db\right|
		\le\int_{|b|\ge w/2}Ce^{-m_1|b|}\,db
		\le\frac{2C}{m_1}e^{-m_1w/2}.
		\]
		Combining this with \eqref{eq:momentminussum}, \eqref{eq:disminusconcov} and \eqref{eq:riemanndiff} gives
		\[
		\begin{aligned}
			&\left|\int x^n\,\nu_{a,w,p}(dx)-\int_{\mathbb R}e^{-ipb}C_f(b,n)\,db\right|\\
			&\qquad\le Cw^3e^{-cw}+Cw^{-1}+w\gamma_a(w)
			+wa(C'_w+B_wP)+\frac{2C}{m_1}e^{-m_1w/2},
		\end{aligned}
		\]
		for every $p\in\frac{2\pi}{w}\mathbb Z\cap I$, all large $w$ and all small $a$.
		This completes the proof of the lemma by first sending $a\downarrow0$
		and then $w\to\infty$.
	\end{proof}
	
	Define
	\[
	E(p,m):=\sqrt{p^2+m^2},\quad
	\widehat q(p):=\int_{\mathbb R}e^{-ipx}q(x)\,dx,\quad
	G_g(E):=\int_0^\ell g(t)e^{-tE}\,dt.
	\]
	The K\"all\'en--Lehmann spectral formula in \eqref{eq:KL} says
	\[
	H(x,t)=\int_{-\infty}^\infty e^{ipt}\int_0^\infty
	\frac{e^{-|x|E(p,m)}}{2E(p,m)}\frac m\pi\,\rho(dm)\,dp.
	\]
	Therefore, Fourier inversion gives
	\begin{equation}\label{eq:HFourier}
		\int_0^\infty\frac{me^{-|x|E(p,m)}}{E(p,m)}\,\rho(dm)
		=\int_{-\infty}^\infty H(x,t)e^{-ipt}\,dt,
		\qquad \forall x>0.
	\end{equation}
	Since $f^\theta$ uses points $(x,-s)$ and $f_{b,n}$ uses points $(y+b,t+n)$,
	\[
	C_f(b,n)=\int_{\mathbb R^4}q(x)q(y)g(s)g(t)
	H(y+b-x,t+n+s)\,dx\,dy\,ds\,dt.
	\]
	
	Its Fourier transform, with $r=b+y-x$, is
	\begin{align}
		&\int_{\mathbb R}e^{-ipb}C_f(b,n)\,db\nonumber\\
		&\quad=\int_{\mathbb R}\int_{\mathbb R^4}
		e^{-ip(r+x-y)}q(x)q(y)g(s)g(t)H(r,t+n+s)\,dx\,dy\,ds\,dt\,dr\nonumber\\
		&\quad\overset{\eqref{eq:HFourier}}{=}|\widehat q(p)|^2\int_{\mathbb R_{\ge0}^2}g(s)g(t)
		\int_0^\infty\frac{me^{-(t+n+s)E(p,m)}}{E(p,m)}\,\rho(dm)\,ds\,dt\nonumber\\
		&\quad=|\widehat q(p)|^2\int_0^\infty\frac{me^{-nE(p,m)}}{E(p,m)}
		|G_g(E(p,m))|^2\,\rho(dm)\nonumber\\
		&\quad=\int_0^\infty e^{-nE(p,m)}W(p,m)\,\rho(dm),\label{eq:C_fFourier}
	\end{align}
	where we used $H(x,t)=H(t,x)$ and
	\[
	W(p,m):=\frac m{E(p,m)}|\widehat q(p)|^2|G_g(E(p,m))|^2.
	\]
	Define a measure $\nu_p$ on $[0,1]$ by
	\[
	\nu_p(A):=\int\ind{\{e^{-E(p,m)}\in A\}}W(p,m)\,\rho(dm),
	\qquad \forall \text{ Borel set }A\subset[0,1].
	\]
	It is the pushforward of $W(p,m)\rho(dm)$ under $m\mapsto e^{-E(p,m)}$.
	Lemma~\ref{lem:continuum} and \eqref{eq:C_fFourier} give convergence of moments to
	those of $\nu_p$.
	
	\begin{lemma}\label{lem:test}
		For each compact interval $I \subset \mathbb R$ of positive length and continuous $\Psi:I\times[0,1]\to\mathbb R$,
		\[
		\lim_{w\to\infty}\limsup_{a\downarrow0}
		\max_{p\in\frac{2\pi}{w}\mathbb Z\cap I}
		\left|\int\Psi(p,x)\,\nu_{a,w,p}(dx)
		-\int\Psi(p,x)\,\nu_p(dx)\right|=0.
		\]
	\end{lemma}
	\begin{proof}
		By the Stone--Weierstrass theorem, $\Psi$ can be uniformly approximated by polynomials in $p$ and $x$. Together with the uniform bound on the total mass (i.e., $n=0$), Lemma~\ref{lem:continuum} gives the desired convergence.
	\end{proof}

With the convergence result for the spectral measures at hand, we are ready to prove the main proposition.
    
	\begin{proof}[Proof of Proposition~\ref{prop:finite}]
		Let $\lambda_*\in (\lambda,2m_1)$. Since $\widehat q(0)>0$, we may choose $p_0>0$ such that
		\[
		\sqrt{p_0^2+\lambda^2}<\lambda_*<2m_1,\qquad
		\widehat q(p)\ne0\quad\forall |p|\le p_0,\qquad I:=[-p_0,p_0].
		\]
		We always choose $a$ small so that every $p\in\frac{2\pi}{w}\mathbb Z\cap I$ is allowed, i.e., $p_0<\pi/a$.
		Pick $J\in\mathbb N$ distinct support points of $\rho$,
		\[
		m_1\le\lambda_1<\cdots<\lambda_J\le \lambda.
		\]
		Their spectral curves
		\[
		y_j(p)=e^{-E(p,\lambda_j)},\qquad p\in I,
		\]
		are continuous in $p$ and satisfy $1>y_1(p)>\cdots>y_J(p)>e^{-\lambda_*}$. Since $I$ is compact and $J<\infty$, the mutual distances of the curves are uniformly positive. Their distances from $1$ and $e^{-\lambda_*}$ are also uniformly positive.
		Pick $\varepsilon>0$ small so that the sets $\{u \in \mathbb R^2: |u-(p,y_j(p))|\le\varepsilon\text{ for some }p\in I\}$
		are mutually disjoint and contained in $\{(p,y): e^{-\lambda_*}<y<1\}$.
		Define the continuous functions
		\[
		\Psi_j(p,y):=\max\{1-|y-y_j(p)|/\varepsilon,0\}
		\]
		with disjoint supports around these curves. Let
		\[
		L_j(p):=\int\Psi_j(p,y)\,\nu_p(dy)
		=\int\Psi_j(p,e^{-E(p,m)})W(p,m)\,\rho(dm),\qquad j=1,\ldots,J.
		\]
		Note that $W(p,m)>0$ for every $p\in I$, $m>0$. At $m=\lambda_j$, $\Psi_j(p,e^{-E(p,\lambda_j)})=1$, so it is positive in a neighborhood of $\lambda_j$.

		Since $\lambda_j\in\supp(\rho)$, $L_j(p)>0$.
		Since both $\Psi_j$ and $W$ are continuous in $p$, the dominated convergence
		theorem implies that $L_j(p)$ is continuous in $p\in I$. Compactness gives
		\[
		d_J:=\min_{1\le j\le J}\min_{p\in I}L_j(p)>0.
		\]
		Lemma~\ref{lem:test} implies that for all sufficiently large fixed $w$,
		and then all sufficiently small $a$,
		\[
		\int\Psi_j(p,x)\,\nu_{a,w,p}(dx)\ge d_J/2,\qquad \forall
		j=1,\ldots,J,\quad p\in\tfrac{2\pi}{w}\mathbb Z\cap I.
		\]
		The definition of $\nu_{a,w,p}$ in \eqref{eq:Pi_pandnu} gives
		\[
		w\sum_E\Psi_j(p,e^{-E})\|P_E\Pi_pv_{a,w}\|^2\ge d_J/2,\qquad \forall
		j=1,\ldots,J,\quad p\in\tfrac{2\pi}{w}\mathbb Z\cap I.
		\]
		Each factor in the sum is nonnegative. So there exists $E_{j,p}$ such that
		$\Psi_j(p,e^{-E_{j,p}})>0$ and $\|P_{E_{j,p}}\Pi_pv_{a,w}\|^2>0$,
		which implies
		\[
		0<E_{j,p}<\lambda_*,\qquad P_{E_{j,p}}\Pi_pv_{a,w}\ne0.
		\]
		Since $P_E$ commutes with $\Pi_p$,
		\[
		\operatorname{range}(P_E\Pi_p)=\operatorname{range}(P_E)
		\cap\operatorname{range}(\Pi_p).
		\]
		Thus $P_E\Pi_pv_{a,w}\ne0$ implies the existence of an eigenstate with both energy $E$ and momentum $p$. For a fixed $p$, the disjoint supports of the $\Psi_j$ force the $J$ energies to be distinct. For different $p$, the orthogonal decomposition in \eqref{eq:Hdecomposition} implies that the vectors belong to orthogonal ranges of $\Pi_p$. Therefore,
		\[
		N_{a,w}(\lambda_*)\ge J\left|\tfrac{2\pi}{w}\mathbb Z\cap I\right|
		\ge Jc_1w,\qquad\text{for all large }w\text{ and small }a.
		\]
		Combining this with Proposition~\ref{prop:count},
		\[
		Jc_1w\le\liminf_{a\downarrow0}N_{a,w}(\lambda_*)
		\le\limsup_{a\downarrow0}N_{a,w}(\lambda_*)\le C(\lambda_*)w
		\]
		for all large $w\in\{2^kw_0:k\in\mathbb N\cup\{0\}\}$.
		Therefore $J\le C(\lambda_*)/c_1$ independently of the finite selection.
	\end{proof}

    We are ready to prove our main result. We generalize Proposition \ref{prop:finite} from $h=1$ to all $h>0$ by the scaling relation.

	\begin{proof}[Proof of Theorem~\ref{th:main} and Corollary~\ref{cor:cov}]
		When $h=1$, the first part of Theorem~\ref{th:main} follows from Proposition~\ref{prop:finite} directly. The support of $\rho$ has minimum $m_1$.  An isolated support point of a positive measure has positive mass, so $C:=\rho(\{m_1\})>0$.
		Choose $\epsilon>0$ with $\rho((m_1,m_1+\epsilon])=0$.
		
		By \cite[Theorem~1]{CJN20c},
		\[
		K(t)=\int_{m_1}^\infty e^{-m|t|}\,\rho(dm).
		\]
		From \cite[Corollary~1]{CJN20c}, $M:=\rho((m_1,\infty))\in(0,\infty)$.
		So
		\[
		0\le e^{m_1t}K(t)-C
		=\int_{(m_1,\infty)}e^{-(m-m_1)t}\,\rho(dm)
		\le Me^{-\epsilon t},\qquad \forall t>0.
		\]
		This completes the proof of Theorem~\ref{th:main} and
		Corollary~\ref{cor:cov} for the case $h=1$.
		For general $h$, (36) of \cite{CJN20c} gives
		\[
		\lambda^{1/4}H_h(0,\lambda y)=H_{\lambda^{15/8}h}(0,y),
		\qquad \forall \lambda>0.
		\]
		
		Therefore,
		\begin{align*}
			K_h(t)&=\int_{-\infty}^\infty H_h(t,y)\,dy
			=\int_{-\infty}^\infty H_h(0,\sqrt{t^2+y^2})\,dy\\
			&=\int_{-\infty}^\infty (h^{8/15})^{1/4}
			H_1(0,h^{8/15}\sqrt{t^2+y^2})\,dy\\
			&=h^{2/15}\int_{-\infty}^\infty H_1(h^{8/15}t,h^{8/15}y)\,dy\\
			&=h^{-2/5}\int_{-\infty}^\infty H_1(h^{8/15}t,y)\,dy
			=h^{-2/5}K_1(h^{8/15}t),\qquad \forall t>0.
		\end{align*}
		This implies
		\[
		\int_{m_1(h)}^\infty e^{-mt}\,\rho_h(dm)
		=h^{-2/5}\int_{m_1}^\infty e^{-mh^{8/15}t}\,\rho(dm),
		\qquad \forall t>0.
		\]
		By uniqueness of the Laplace transform of finite measures,
		\[
		m_1(h)=h^{8/15}m_1,\qquad
		\rho_h([h^{8/15}c,h^{8/15}d])=h^{-2/5}\rho([c,d]),~\forall0\leq c \leq d,
		\]
		and we may take $\epsilon_h=h^{8/15}\epsilon$. This proves Theorem~\ref{th:main} for each $h>0$. The proof of Corollary~\ref{cor:cov} for $h>0$ is similar to the case $h=1$.
	\end{proof}
	
	\appendix
	\section{Decay of continuum covariance}
	We prove an exponential upper bound for the covariance function $H_h(x,t)$ with the sharp rate $m_1(h)$.
	\begin{lemma}\label{lem:Hdecay}
		For each $h>0$, there exists $C=C(h)\in(0,\infty)$ such that
		\[H_h(x,t)\leq C\exp[-m_1(h)\sqrt{x^2+t^2}],\qquad \forall (x,t)\in \mathbb R^2 \text{ with } \sqrt{x^2+t^2} \geq 1.\]
	\end{lemma}
	\begin{proof}
		Let $r:=\sqrt{x^2+t^2}\geq 1$ and $E:=\sqrt{m^2+p^2}$. By~\eqref{eq:KL} and~\eqref{eq:firstmass},
		\begin{align*}
		H_h(r,0)&=\int_0^\infty \int_{-\infty}^\infty
		\frac{e^{-rE}}{2E}\,dp \frac m\pi\,\rho_h(dm)=\int_{m_1(h)}^\infty \int_{-\infty}^\infty
		\frac{e^{-rE}}{2E}\,dp \frac m\pi\,\rho_h(dm)\\
		&\leq e^{-(r-1)m_1(h)}\int_{m_1(h)}^\infty \int_{-\infty}^\infty
		\frac{e^{-E}}{2E}\,dp \frac m\pi\,\rho_h(dm)=e^{-(r-1)m_1(h)}H_h(1,0),
		\end{align*}
		where we used $E\geq m_1(h)$ in the inequality.
%		We may assume $h=1$ since the proof for general $h>0$ is similar. By~\eqref{eq:KL},
%		\begin{align*}
%			H(0,t)&=\int_0^{\infty} \int_{-\infty}^{\infty} e^{ipt} \frac{1}{2\sqrt{m^2+p^2}} dp \frac{m}{\pi}\, \rho(dm)\\
%			&=\int_0^{\infty} \int_{-\infty}^{\infty}  \frac{e^{ipmt}}{2\sqrt{1+p^2}} dp \frac{m}{\pi}\, \rho(dm)\\
%			&=\int_0^{\infty} K_0(mt) \frac{m}{\pi}\, \rho(dm),
%		\end{align*}
%		where $K_0$ is the modified Bessel function
%		\[K_0(x):=\frac{1}{2}\int_{-\infty}^{\infty} \frac{ixt}{\sqrt{t^2+1}}\, dt,\qquad \forall x>0.\] See pp. 181-183 of \cite{Wat80} for more information about the Bessel function. In particular,
%		\[K_0(x)=\int_0^{\infty} \exp[-x\cosh(t)] \, dt, \qquad \forall x>0.\]
%		Using $\cosh(t)\ge 1+t^2/2$ for all $t\geq 0$, we have
%		\[K_0(x)\le \int_0^{\infty} \exp[-x(1+t^2/2)]=\sqrt{\pi/(2x)} e^{-x},\qquad \forall x>0.\]
%		Therefore,
%		\[0<mK_0(mt)e^{m_1t}\le \sqrt{\pi m/(2t)} e^{-(m-m_1)t} \leq C(m_1)<\infty, \qquad \forall m\geq m_1, t\geq 1. \]
%		Since $\supp{\rho} \subset [m_1,\infty)$,
%		\[H(0,t)\leq \frac{C(m_1)}{\pi} \int_{m_1}^{\infty} e^{-m_1t} \, \rho(dm)\leq \frac{C(m_1)}{\pi} \rho([m_1,\infty)) e^{-m_1t}, \qquad \forall t\geq 1.\]
		This completes the proof of the lemma since $H_h(x,t)=H_h(\sqrt{x^2+t^2},0)$.
	\end{proof}
	
	\section{A polynomial approximation to an energy cutoff}\label{app:cutoff}
	
	The following lemma is from \cite[Lemma 6.2]{OAI26}. We include a proof here because it is crucial for the argument in Section~\ref{sec:lowenergystates}.
	
	%In the following lemma, the extra weight in the high-energy tail is what allows the approximation to be useful, because the number of high-energy states diverges as $a\downarrow0$.
	
	\begin{lemma}[\cite{OAI26}]\label{lem:cutoff}
		Let $z\in[z_1,z_2]\subset(0,\infty)$. For every $D\in\mathbb N$, let
		\[
		t_0:=\lfloor\sqrt D\rfloor,\quad b:=D^{-1/8},\quad
		j_0:=\left\lceil De^{-(z+b/2)}\right\rceil,\quad
		Q_{D,z}(x):=\sum_{j=j_0}^D\binom Dj x^j(1-x)^{D-j}.
		\]
		Then there are $c,C\in(0,\infty)$ such that for all sufficiently large $D$, uniformly in $z\in[z_1,z_2]$,
		\begin{equation}\label{eq:Qdiffvalues}
		\begin{aligned}
			&Q_{D,z}(x)\in[0,1], &&x\in[0,1],\\
			&Q_{D,z}(e^{-E})\ge1-Ce^{-cD^{3/4}}, &&E\in[0,z],\\
			&Q_{D,z}(e^{-E})\le Ce^{-cD^{3/4}}e^{-t_0E}, &&E\ge z+b.
		\end{aligned}
		\end{equation}
		Moreover, $Q_{D,z}$ has monomial degrees between $t_0$ and $D$, and
		the sum of the absolute values of its coefficients is at most $3^D$.
	\end{lemma}
	
	\begin{proof}
		Let $X_x$ be a binomial random variable with parameters $(D,x)$.
		By the binomial formula,
		\[
		Q_{D,z}(x)=\mathbb P(X_x\ge j_0).
		\]
		Then the first inequality in \eqref{eq:Qdiffvalues} follows directly.
		Hoeffding's inequality gives
		\begin{equation}\label{eq:Hoeffding}
		\mathbb P(X_x-Dx\ge Dr)\le e^{-2Dr^2},\qquad
		\mathbb P(X_x-Dx\le-Dr)\le e^{-2Dr^2}, \qquad \forall r>0.
		\end{equation}
		Let $\theta_D:=j_0/D$. Then
		\[
		e^{-(z+b/2)}\le\theta_D=j_0/D\le e^{-(z+b/2)}+D^{-1}.
		\]
		If $0\leq E\le z$ and $x:=e^{-E}$, then for $b\le1$,
		\[
		x-\theta_D\ge e^{-z}(1-e^{-b/2})-D^{-1}
		\ge\tfrac14 e^{-z_2}b-D^{-1}\ge c_1b,
		\qquad\text{for all large }D,
		\]
		where $1-e^{-b/2}\ge b/4$ if $0\le b\le1$. By~\eqref{eq:Hoeffding},
		\[
		1-Q_{D,z}(e^{-E})=1-Q_{D,z}(x)=\mathbb P(X_x<j_0)
		=\mathbb P(X_x-Dx< D(\theta_D-x))\le e^{-2c_1^2D^{3/4}},
		\]
		which gives the second inequality in \eqref{eq:Qdiffvalues}.
		If $E\ge z+b$, then, using $e^{b/2}-1\ge b/2$ for $b\ge0$,
		\[
		\theta_D-e^{-E}\ge e^{-(z+b/2)}-e^{-(z+b)}
		=e^{-(z+b)}(e^{b/2}-1)\ge\tfrac12 e^{-(z_2+1)}b=:c_2b.
		\]
		By~\eqref{eq:Hoeffding},
		\begin{equation}\label{eq:largeEcase}
		\begin{aligned}
			Q_{D,z}(e^{-E})&=\mathbb P(X_{e^{-E}}\ge j_0)\\
			&=\mathbb P(X_{e^{-E}}-De^{-E}\ge D(\theta_D-e^{-E}))
			\le e^{-2c_2^2D^{3/4}},\qquad E\ge z+b.
		\end{aligned}
		\end{equation}
		To obtain the weighted estimate, note that
		\[
		j_0\ge De^{-(z_2+1/2)}=:c_3D,\qquad
		j_0-t_0\ge c_3D/2,\qquad\text{for all large }D.
		\]
		Fix $M\ge\max\{z_2+1,2(\ln2+1)/c_3\}$.
		For $z+b\le E\le M$, \eqref{eq:largeEcase} gives
		\begin{equation}\label{eq:largeEcase1}
		e^{t_0E}Q_{D,z}(e^{-E})
		\le e^{M\sqrt D-2c_2^2D^{3/4}}\le e^{-c_2^2D^{3/4}},
		\qquad\text{for all large }D.
		\end{equation}
		For $E\ge M$,
		\[
		Q_{D,z}(e^{-E})\le\sum_{j=j_0}^D\binom Dj e^{-jE}
		\le2^De^{-j_0E}.
		\]
		Hence
		\[
		e^{t_0E}Q_{D,z}(e^{-E})
		\le\exp[D\ln2-(j_0-t_0)E]
		\le\exp[D(\ln2-c_3M/2)]\le e^{-D}.
		\]
		Combined with \eqref{eq:largeEcase1}, this proves the third inequality in~\eqref{eq:Qdiffvalues}.
		
		Finally, since $j_0\ge c_3D\ge t_0$ for all sufficiently large $D$, all degrees
		of $Q_{D,z}$ belong to $\{t_0,\ldots,D\}$.
		Suppose $Q_{D,z}(x)=\sum_k c_kx^k$. Then
		\[
		\sum_k|c_k|
		\le\sum_{j=j_0}^D\binom Dj\sum_{l=0}^{D-j}\binom{D-j}{l}
		=\sum_{j=j_0}^D\binom Dj2^{D-j}\le3^D.
		\qedhere
		\]
	\end{proof}

\subsection*{AI statement}
The authors began working together on the upper gap question in October 2023. Over the following years, they obtained several partial results without AI assistance, including mixing results for various geometric representations of the Ising model. Some of these mixing results are presented in Section~\ref{sec:CMR}. In October 2026, after reading OpenAI's paper~\cite{OAI26}, the authors recognized that its strategy could be useful for the Ising model. They shared their drafts of the mixing results with AI tools and worked interactively with those tools to adapt the methods. AI tools provided substantial assistance in carrying out these ideas and preparing a preliminary draft. The authors then rewrote the paper in full by hand and AI was used to typeset the handwritten paper. All figures in the paper were created using AI. The authors are responsible for the contents.

\section*{Acknowledgments}
The first author would like to thank Federico Camia and Chuck Newman for many useful discussions. The first author was partially supported by the National Natural Science Foundation of China (No. 12271284 and No. 12226001). The second author was supported by the Independent Research Fund Denmark (No. 6219-00007B, Mass Spectrum of the Near-Critical Ising Model using Stochastic Geometry).

\bibliographystyle{abbrv}
\bibliography{bibliography}

\begin{thebibliography}{10}

\bibitem{AHP20}
M.~Aizenman, M.~Harel, and R.~Peled.
\newblock Exponential decay of correlations in the 2{D} random field {I}sing model.
\newblock {\em J. Stat. Phys.}, 180(1-6):304--331, 2020.

\bibitem{lopez2026ising}
T.~Alcalde~L{\'o}pez, L.~Heeney, and M.~Lis.
\newblock {The Ising magnetisation field and the Gaussian free field}.
\newblock {\em arXiv preprint arXiv:2602.05886}, 2026.

\bibitem{BF85a}
J.~Bricmont and J.~Fr\"ohlich.
\newblock Statistical mechanical methods in particle structure analysis of lattice field theories. {I}. {G}eneral theory.
\newblock {\em Nuclear Phys. B}, 251(4):517--552, 1985.

\bibitem{BF85b}
J.~Bricmont and J.~Fr\"ohlich.
\newblock Statistical mechanical methods in particle structure analysis of lattice field theories. {II}. {S}calar and surface models.
\newblock {\em Comm. Math. Phys.}, 98(4):553--578, 1985.

\bibitem{buchholz1986causal}
D.~Buchholz and E.~H. Wichmann.
\newblock Causal independence and the energy-level density of states in local quantum field theory.
\newblock {\em Comm. Math. Phys.}, 106(2):321--344, 1986.

\bibitem{CGN15}
F.~Camia, C.~Garban, and C.~M. Newman.
\newblock Planar {I}sing magnetization field {I}. {U}niqueness of the critical scaling limit.
\newblock {\em Ann. Probab.}, 43(2):528--571, 2015.

\bibitem{CGN16}
F.~Camia, C.~Garban, and C.~M. Newman.
\newblock Planar {I}sing magnetization field {II}. {P}roperties of the critical and near-critical scaling limits.
\newblock {\em Ann. Inst. Henri Poincar\'e{} Probab. Stat.}, 52(1):146--161, 2016.

\bibitem{CJN20a}
F.~Camia, J.~Jiang, and C.~M. Newman.
\newblock Exponential decay for the near-critical scaling limit of the planar {I}sing model.
\newblock {\em Comm. Pure Appl. Math.}, 73(7):1371--1405, 2020.

\bibitem{CJN20c}
F.~Camia, J.~Jiang, and C.~M. Newman.
\newblock A {G}aussian process related to the mass spectrum of the near-critical {I}sing model.
\newblock {\em J. Stat. Phys.}, 179(4):885--900, 2020.

\bibitem{CJN25}
F.~Camia, J.~Jiang, and C.~M. Newman.
\newblock The {G}aussian process for particle masses in the near-critical {I}sing model.
\newblock In {\em Proceedings of the International Consortium of Chinese Mathematicians, 2020}, pages 129--147. International Press of Boston, Inc., 2025.

\bibitem{CH00}
M.~Caselle and M.~Hasenbusch.
\newblock Critical amplitudes and mass spectrum of the 2{D} {I}sing model in a magnetic field.
\newblock {\em Nucl. Phys. B}, 579(3):667--703, 2000.

\bibitem{CMR98}
L.~Chayes, J.~Machta, and O.~Redner.
\newblock Graphical representations for {I}sing systems in external fields.
\newblock {\em J. Statist. Phys.}, 93(1-2):17--32, 1998.

\bibitem{CTW10}
R.~Coldea, D.~Tennant, E.~Wheeler, E.~Wawrzynska, D.~Prabhakaran, M.~Telling, K.~Habicht, P.~Smeibidl, and K.~Kiefer.
\newblock Quantum criticality in an {I}sing chain: experimental evidence for emergent ${E}_8$ symmetry.
\newblock {\em Science}, 327(5962):177--180, 2010.

\bibitem{ding2023phase}
J.~Ding, F.~Huang, and A.~Xia.
\newblock {A phase transition and critical phenomenon for the two-dimensional random field Ising model}.
\newblock {\em arXiv preprint arXiv:2310.12141}, 2023.

\bibitem{DSS23}
J.~Ding, J.~Song, and R.~Sun.
\newblock A new correlation inequality for {I}sing models with external fields.
\newblock {\em Probab. Theory Related Fields}, 186(1-2):477--492, 2023.

\bibitem{DCHN11}
H.~Duminil-Copin, C.~Hongler, and P.~Nolin.
\newblock Connection probabilities and {RSW}-type bounds for the two-dimensional {FK} {I}sing model.
\newblock {\em Comm. Pure Appl. Math.}, 64(9):1165--1198, 2011.

\bibitem{ES88}
R.~G. Edwards and A.~D. Sokal.
\newblock Generalization of the {F}ortuin-{K}asteleyn-{S}wendsen-{W}ang representation and {M}onte {C}arlo algorithm.
\newblock {\em Phys. Rev. D (3)}, 38(6):2009--2012, 1988.

\bibitem{FKG71}
C.~M. Fortuin, P.~W. Kasteleyn, and J.~Ginibre.
\newblock Correlation inequalities on some partially ordered sets.
\newblock {\em Comm. Math. Phys.}, 22:89--103, 1971.

\bibitem{GJ87}
J.~Glimm and A.~Jaffe.
\newblock {\em Quantum physics}.
\newblock Springer-Verlag, New York, second edition, 1987.
\newblock A functional integral point of view.

\bibitem{GJS74}
J.~Glimm, A.~Jaffe, and T.~Spencer.
\newblock The {W}ightman axioms and particle structure in the {${ P}(\phi)_{2}$} quantum field model.
\newblock {\em Ann. of Math. (2)}, 100:585--632, 1974.

\bibitem{Gri67}
R.~B. Griffiths.
\newblock Correlations in {I}sing ferromagnets. {I}, {II}.
\newblock {\em J. Math. Phys.}, 8(3):478--489, 1967.

\bibitem{haag1965does}
R.~Haag and J.~A. Swieca.
\newblock {When does a quantum field theory describe particles?}
\newblock {\em Comm. Math. Phys.}, 1(4):308--320, 1965.

\bibitem{JK26}
J.~Jiang and F.~R. Klausen.
\newblock A simple proof of exponential decay for the near-critical planar {I}sing model.
\newblock {\em Lett. Math. Phys.}, 116(5):Paper No. 125, 13, 2026.

\bibitem{KS68}
D.~G. Kelly and S.~Sherman.
\newblock General {G}riffiths' inequalities on correlations in {I}sing ferromagnets.
\newblock {\em J. Math. Phys.}, 9(3):466--484, 1968.

\bibitem{KR22}
F.~R. Klausen and A.~Raoufi.
\newblock Mass scaling of the near-critical 2{D} {I}sing model using random currents.
\newblock {\em J. Stat. Phys.}, 188(3):Paper No. 21, 21, 2022.

\bibitem{KST23}
L.~K\"ohler-Schindler and V.~Tassion.
\newblock Crossing probabilities for planar percolation.
\newblock {\em Duke Math. J.}, 172(4):809--838, 2023.

\bibitem{Leb74}
J.~L. Lebowitz.
\newblock G{HS} and other inequalities.
\newblock {\em Comm. Math. Phys.}, 35:87--92, 1974.

\bibitem{OAI26}
{OpenAI}.
\newblock {An Isolated Particle Pole for the Two-Dimensional O(3) Spin Field}.
\newblock OpenAI Math Release preprint, 2026.

\bibitem{OAI26a}
{OpenAI}.
\newblock {The canonical massive continuum limit of the two-dimensional O(3) model}.
\newblock OpenAI Math Release preprint, 2026.

\bibitem{OS73}
K.~Osterwalder and R.~Schrader.
\newblock Axioms for {E}uclidean {G}reen's functions.
\newblock {\em Comm. Math. Phys.}, 31:83--112, 1973.

\bibitem{OS75}
K.~Osterwalder and R.~Schrader.
\newblock Axioms for {E}uclidean {G}reen's functions. {II}.
\newblock {\em Comm. Math. Phys.}, 42:281--305, 1975.
\newblock With an appendix by Stephen Summers.

\bibitem{van2026double}
D.~van Engelenburg, L.~Heeney, and M.~Lis.
\newblock {Double cluster swapping for spin models: Pfaffian relations and sharpness}.
\newblock {\em arXiv preprint arXiv:2609.01362}, 2026.

\bibitem{Zam89a}
A.~B. Zamolodchikov.
\newblock Integrable field theory from conformal field theory.
\newblock In {\em Integrable systems in quantum field theory and statistical mechanics}, volume~19 of {\em Adv. Stud. Pure Math.}, pages 641--674. Academic Press, Boston, MA, 1989.

\bibitem{Zam89b}
A.~B. Zamolodchikov.
\newblock Integrals of motion and {$S$}-matrix of the (scaled) {$T=T_c$} {I}sing model with magnetic field.
\newblock {\em Internat. J. Modern Phys. A}, 4(16):4235--4248, 1989.

\end{thebibliography}

\end{document}